\documentclass[11pt]{article}
\usepackage[utf8]{inputenc}
\usepackage[T1]{fontenc}
\usepackage{graphicx}
\usepackage{braket}
\usepackage{amsmath}
\usepackage{amssymb}
\usepackage{physics}
\usepackage{amsthm}
\usepackage{algorithm,algpseudocode}
\usepackage[margin=1in]{geometry}

\theoremstyle{plain}
\newtheorem{theorem}{Theorem}
\newtheorem{proposition}[theorem]{Proposition}
\newtheorem{lemma}[theorem]{Lemma}

\theoremstyle{remark}

\allowdisplaybreaks

\usepackage{hyperref}
\usepackage{xcolor}

\usepackage{booktabs}
\usepackage{mathrsfs}
\usepackage{setspace}
\usepackage{subcaption}
\usepackage{authblk}
\usepackage{todonotes}
\usepackage{csquotes}
\hypersetup{}
\usepackage[numbers]{natbib}
\usepackage{doi}
\usepackage{hyperref}
\hypersetup{
  colorlinks=true,
  linkcolor=blue!50!black!,
  urlcolor=red!50!black!,
  citecolor=green!50!black!,
}

\newcommand{\retr}{\Re \Tr}

\newcommand{\vect}{\text{vec}}
\newcommand{\mat}{\text{mat}}

\newcommand{\Tj}{(L_j-\ell_j)^2\newprod \matqsd}
\newcommand{\propref}[1]{Proposition \ref{#1}}
\newcommand{\lemref}[1]{Lemma \ref{#1}}
\newcommand{\residual}[2]{\mathcal{R}\big[#1,#2\big]}
\newcommand{\inner}[2]{\langle#1,#2\rangle}
\newcommand{\numq}{L}
\newcommand{\dynF}{{F}}
\newcommand{\fro}{\mathsf{F}}
\newcommand{\transpose}{\top}
\newcommand{\newprod}{\triangleright}

\newcommand{\matqsd}{{\Psi}}
\newcommand{\psiqsd}{{\psi}}
\newcommand{\psilr}{{\phi}}
\newcommand{\matlr}{{\Phi}}
\newcommand{\matode}{{X}}
\newcommand{\rholr}{\varrho}

\newcommand{\SX}[1]{\sigma_X^{(#1)}}
\newcommand{\SY}[1]{\sigma_Y^{(#1)}}
\newcommand{\SZ}[1]{\sigma_Z^{(#1)}}
\newcommand{\SP}[1]{\sigma_{+}^{(#1)}}
\newcommand{\SM}[1]{\sigma_{-}^{(#1)}}

\newcommand{\RGD}[3]{\mathscr{D}#1\big[#2; #3\big]}
\newcommand{\matA}{\mathscr{A}}

\usepackage{newtxtext,newtxmath}
\newcommand{\unit}{\mathbb{I}}
\newcommand{\myeq}[1]{\mathrel{\overset{\text{#1}}{=}}}
\newcommand{\myle}[1]{\overset{\text{#1}}{\le}}
\newcommand{\opC}[2]{\mathscr{C}[#1;#2]}
\usepackage{xcolor}

\title{Dynamically Optimal Stochastic Unraveling on Low-Rank Manifolds for Simulating Lindblad Equations}
\author[1]{Wuhai Tang \thanks{twh-2020@sjtu.edu.cn}}
\affil[1]{School of Mathematical Sciences, Shanghai Jiao Tong University, Shanghai, 200240, China}
\author[1,2]{Yu Cao \thanks{yucao@sjtu.edu.cn}}
\affil[2]{Institute of Natural Sciences \& Ministry of Education Key Laboratory in Scientific and Engineering Computing, Shanghai Jiao Tong University, Shanghai 200240, China}

\date{\today}

\begin{document}

\maketitle

\begin{abstract}
Stochastic unraveling is a widely used method for simulating Lindblad equations by representing the density matrix as an ensemble of stochastic wave functions. This method yields a significant memory reduction, at the cost of statistical uncertainty. For many-body systems, the memory cost per trajectory remains prohibitive, thereby necessitating low-rank structure. A natural yet largely unexplored question is how to find the most efficient unraveling dynamics under a prescribed hardware memory constraint (formulated by adopting a fixed low-rank manifold). This work addresses this problem by developing a two-stage framework for low-rank manifold-constrained unraveling scheme. Firstly, for a bipartite system, we derive a family of low-rank unraveling schemes by following the dynamical low-rank approximation of quantum state diffusion in a pathwise fashion. Secondly, within the family of low-rank unraveling schemes, we develop the dynamically optimal low-rank unraveling scheme that exploits the phase degrees of freedom to minimize the bias or the variance of a given observable, depending on the structure of the Lindblad operator. Numerically, we demonstrate and validate the efficacy of our phase-optimized low-rank unraveling scheme through the XX chain and the XXZ chain.
\end{abstract}


\section{Introduction}
Every realistic quantum system is interacting with the environment, which could exhibit phenomena not being observed in closed systems. When the system-environment coupling is weak, the Lindblad equation offers a convenient model for describing such an open quantum system, and it is well-known that Lindblad equation is the only form for the completely-positive trace-preserving (CPTP) quantum Markov semigroups \cite{gorini1976com,lindblad1976generators}:
\begin{align}
\label{eqn:Lindblad}
    \dot\rho=\mathcal{L}(\rho)
=-i[H,\rho]
+\sum_{j=1}^d \Big(L_j\rho L_j^{\dagger}
-\frac12\{L_j^{\dagger}L_j,\rho\}\Big),
\end{align}
where $\mathcal{L}$ is the Markovian generator, $H$ is the effective Hamiltonian, and the $L_j$ are Lindblad operators arising from the interaction. $\rho$ is the density matrix of the system, which is positive semidefinite with unit trace. This dynamics has found profound applications in studying quantum systems, e.g., quantum optics \cite{breuer_theory_2007}, quantum thermodynamics \cite{alicki_introduction_2018}, and quantum computing \cite{verstraete_quantum_2009}.

A major computational challenge is the memory cost. The density matrix $\rho$ is an $N \times N$ matrix (in particular, $N$ grows exponentially with the number of particles), so only saving the matrix costs $\mathcal{O}(N^2)$.
A well-known method that could reduce the memory cost is stochastic unraveling, which simulates an ensemble of trajectories $\psiqsd_t$ each with $\order{N}$ memory cost, and the density matrix can be recovered as follows $\rho_t = \mathbb{E}[ \psiqsd_t \psiqsd_t^{\dagger}]$. Each trajectory independently follows certain stochastic dynamics \cite{dalibard1992wave,gisin1992quantum}; therefore, the significant memory reduction of this trajectory method has the cost of statistical uncertainty, which relates to the total computational cost. There are two classical families of stochastic dynamics, quantum state diffusion (QSD) and Monte Carlo wave function (MCWF). The MCWF (also known as the quantum jump method), either evolves the state by following non-Hermitian deterministic dynamics, or follows certain random Poisson-type jumps \cite{dalibard1992wave,dum1992monte,plenio1998quantum}. The QSD takes the form of stochastic differential equations (SDEs) and employs nonlinear drift and diffusion terms that could ensure that every trajectory says in the unit sphere \cite{gisin1992quantum,percival1998quantum}.

For many-body quantum systems, even $\order{N}$ storage can still be prohibitive. In many interesting examples, the open system may possess entanglement entropy with only area law scaling; for a 1D chain, area law means that the entanglement entropy is $\mathcal{O}(1)$.
In particular, for a bipartite system with dimensions $m$ and $n$ respectively for these two sub-system ($N=mn$), the wave function on this bipartite system often can be well approximated with rank $r\ll \min{(m,n)}$. Therefore, it is natural to use dynamical low-rank approximation (DLRA) for  which the dynamics of the state is confined to a fixed-rank manifold by constantly projecting its velocity field onto its tangent space \cite{koch2007dynamical,lubich2014projector}. Related low-rank representations have been used to solve open many-body systems, see e.g., \cite{zwolak2004mixed,verstraete2004matrix,verstraete2008matrix,le_bris_low-rank_2013,weimer2021simulation,appelo_kraus_2025}. As for the stochastic unraveling, tensor jump method (TJM) was proposed to apply an idea in the similar flavor as DLRA on matrix product state to improve quantum jump methods \cite{sander2025large}. Moreover, the DLRA of the density matrix $\rho$ was also used as a control variate in stochastic unraveling \cite{le2015adaptive}.

Despite many advances in this field, the question of finding the \enquote{optimal unraveling} is still relatively understudied. This question of finding the optimal stochastic realization is based on a simple observation: the stochastic unraveling of the Lindblad equation is not unique. In particular, there is a large family of stochastic processes whose second moment follows  \eqref{eqn:Lindblad}, but the resulting stochastic dynamics have different trajectory-level properties, such as the entanglement entropy or the variance of a given observable. 
This degree of freedom has been exploited to design efficient schemes. For instance, Lacroix had used this idea to optimize the simulation for Schr{\"o}dinger's equation \cite{lacroix2005optimizing}. For Lindblad dynamics, there are two directions which are complementary with each other.
Vovk and Pichler minimized the local growth of entanglement entropy for both diffusion and jump processes by optimizing the phase factor in the unraveling schemes \cite{vovk2022entanglement}. Their scheme can lead to an area-law entanglement entropy which otherwise had volume-law scaling for certain parameter regions.
However, they have not considered the stochastic fluctuation which is tightly related to the total computational costs.
An independent direction was studied by \cite{cao2026dynamically} proposing to optimize the growth rate of the variance of an observable for unraveling schemes; however, \cite{cao2026dynamically} only focused on reducing the variance for the dense representation of the wave function, so that it is not directly applicable to many-body systems.

The above mentioned two lines of development precisely addressed one side of the computational trade-off between memory and computational cost (i.e., statistical uncertainty). An understudied question is how to find the most efficient stochastic approximation algorithm, under a given memory constraint.

\subsection*{Main contribution}

This paper aims to address the question of finding a local-in-time optimal stochastic unraveling scheme under a realistic setup: finding the dynamics that costs less (namely, fewer samples) or has lower bias, under the fixed memory constraint (namely, restricted by the physical hardware at hand). This problem is formulated mathematically by finding the dynamically optimal unraveling scheme on the low-rank manifold, which minimizes the bias or the variance in a certain sense.
For simplicity, we consider a bipartite quantum system (similar to \cite{vovk2022entanglement}) in this work, and a generalization to many-body operators by developing quantum state diffusion on different tensor networks will be left as future work. Moreover, we will focus on the diffusion-type unraveling schemes for simplicity.
 
Theoretically, our framework can be divided into two stages:
\begin{itemize}
\item Given a fixed bipartite low-rank manifold, we derive the dynamically optimal SDE dynamics with only $\order{(m+n)r}$ space complexity. 
More specifically, for this bipartite wave function $\psiqsd$, we use a matricized form $\matqsd$ to represent it. We derive the low-rank Stratonovich-type QSD based on the low-rank decomposition $\matlr =USV^\transpose$; the norm-preservation constraint of the wave function and the orthogonality constraints of $U$ and $V$ are preserved; see \propref{thm::local_sde}.
This formalism is built based on the framework of dynamical low-rank approximation by Koch and Lubich in \cite{koch2007dynamical} for matrix ODEs, and the additional ingredients are structure-preservation constraints.

\item For the resulting family of low-rank coupled SDE for $U$, $S$ and $V$ from the first stage, we design a greedy-type algorithm that chooses the optimal phase locally in time. For a generic Lindblad operator $L_j$, the real-valued phase $\theta_j$ of the diffusion term is used to minimize the growth rate of the bias of the density matrix; see \lemref{lemma:dm}. If $L_j$ is one-sided, the bias of the density matrix is independent of the associated phase degree of freedom, and we turn to minimize the growth rate of the variance of a given observable; see \propref{thm:phase}.
\end{itemize}

Numerically, we test our new scheme on XX chain and XXZ chain, and we observe that the error is moderate with low-rank schemes, and the RMSE can be reduced with our optimized scheme.

We remark that our approach below has a different motivation and formalism compared to other previous works in \cite{le2015adaptive,cao_stochastic_2018,kazashi2025dynamical} on where the matrix form was originated and/or how the low-rankness was formulated; these previous works focused on projected the dense SDE into a coupled deterministic basis and a lower-dimensional stochastic components, and focused on reducing the dimension of the stochastic representation; however, this paper focuses on the finding a self-consistent SDE dynamics on the low-rank manifold directly. Even though our notation and formula derivation focus on the time-independent case for  clarity, our approach also applies to time-dependent Lindblad equations with no fundamental difference.

\subsection*{Notations} We consider the Lindblad equation in a finite Hilbert space $\mathcal{H}=\mathbb{C}^N$ where $N$ is the dimension of the quantum system. $A^\transpose$ means the plain transpose of a matrix $A$,  $\bar{A}$ means the element-wise complex conjugation, and $A^\dagger = \bar{A}^{\transpose} $ means conjugate transpose. The inner product between vectors is defined as $\langle \phi,\psi\rangle = \phi^\dagger\psi$. The Frobenius inner product (also known as the Hilbert-Schmidt inner product) between matrices is $\langle A,B\rangle_{\fro} = \Tr(A^\dagger B)$.  $\norm{\cdot}_{\fro}$ is the Frobenius norm of a matrix, $\norm{\cdot}_p$ is the Schatten-$p$ norm for $p\in [1,\infty]$, and $\| \cdot \|$ is the 2-norm. 

By default, our vectorization is row-major with algebraic rule $\vect(AXB^\transpose) = (A\otimes B) \vect(X)$, and the inverse mapping for vectorization $\psiqsd=\vect(\matqsd)$ is denoted as matricization $\matqsd = \mat(\psiqsd)$. More specifically, the relation can be understood as $\matqsd = \sum_{i,j} a_{i,j} \ketbra{i}{j}$ for the matrix form and $\psiqsd = \sum_{i,j} a_{i,j} \ket{i, j}$ for the vector form. For simplicity, we denote $H \psiqsd$ in matricization form as $H \newprod \matqsd:= \mat\big(H \vect (\matqsd)\big)$. It is easy to validate the following rule
\begin{align*}
A \newprod (B \newprod \matqsd) = (A B)\newprod \matqsd.
\end{align*}
For any matrix $U \in \mathbb{C}^{m\times r}$ with orthonormal columns, we define $P_U = U U^\dagger$, $P_U^{\perp} = I - P_U$. 
Suppose $\mathcal{H}$ is a Hilbert space, and for $F:\mathcal{H}\rightarrow \mathcal{H}$, the real Gâteaux derivative is defined as 
$\RGD{F}{\psi}{v} := \left.\frac{d}{d\varepsilon}\right|_{\varepsilon=0} 
F(\psi+\varepsilon v)$, $\varepsilon\in\mathbb{R}$, $\psi, v\in \mathcal{H}$.

For the diffusion-type unraveling schemes, we will use $\psiqsd$ to represent its wave function in the original vector representation, and $\matqsd = \mat (\psiqsd)$ is the associated matrix version; similarly, for low-rank quantum state diffusion, we will use $\psilr$ and $\matlr$ to represent the vector and matrix representations respectively.

\section{Low-rank dynamics of quantum state diffusion}
\label{section:lowrank}

As we discussed above, we aim at finding an efficient approximate dynamics under the fixed memory constraint (formulated as a fixed low-rank manifold). The bipartite wave function $\psiqsd = \sum_{i,j} \psi_{i,j} \ket{i}\ket{j}$ can be viewed as a matrix $\matqsd = \sum_{i,j} \psi_{i,j} \ket{i}\bra{j}$, so that the low-rank SDE dynamics that we seek for is tightly connected to low-rank approximation for matrix ODEs in \cite{koch2007dynamical}.
We will revisit the quantum state diffusion first in Section \ref{subsec::revist}.
Then we will develop a stochastic dynamical low-rank approximation ansatz of quantum state diffusion in a physically motivated low-rank manifold, based on the idea of DLRA in \cite{koch2007dynamical} for matrix ODEs. The main result is a coupled low-rank stochastic dynamics in \propref{thm::local_sde}.

\subsection{A revisit of quantum state diffusion}
\label{subsec::revist}

Quantum state diffusion (QSD) is a diffusion-type dynamics, driven by independent Wiener processes $W_j$, usually one for each Lindblad operator $L_j$ \cite{gisin1992quantum,percival1998quantum}. The Wiener processes were also generally chosen as complex-valued ones in early literatures, which can then be decomposed into independent real and imaginary components. Therefore, for simplicity and without loss of generality, we will exclusively focus on the real-valued Wiener processes here.
We directly consider the following phase-dependent QSD \cite{cao2026dynamically,vovk2022entanglement}, which contains the canonical QSD as a special case:
\begin{align}
\label{eqn:homo_qsd}
\left\{
\begin{aligned}
    \dd\psiqsd &= a^I(\psiqsd)\ \dd t + \sum_{j} g_{j,\theta}(\psiqsd)\ \dd W_j, \\
    a^I(\psiqsd) &= \Big(-i H - \frac12\sum_j\big(L_j^{\dagger}L_j-2 \ell_j^{*}L_j+\abs{\ell_j}^{2}\big)\Big)\psiqsd, \\
    g_{j,\theta}(\psiqsd) &= e^{i\theta_j(\psiqsd)} g_j(\psiqsd), \qquad g_j(\psiqsd) = (L_j-\ell_j)\psiqsd,
    \qquad \ell_j=\inner{\psiqsd}{L_j\psiqsd}.
\end{aligned}\right.
\end{align}
Here, the function $\theta_{j}$ can be an arbitrary real-valued function, which connects to the quadrature in homodyne measurement  \cite{albarelli_pedagogical_2024,vovk2022entanglement,cao2026dynamically}.
The standard QSD refers to the case $\theta_j \equiv 0$. 
This QSD choice is known to have an additional nice property: the scalar-valued function $\ell_j$ makes both the drift and the diffusion tangent to the unit sphere, ensuring that $\norm{\psiqsd_t} = 1$ pathwise for any phase function $\theta_j$; therefore, every trajectory $\psiqsd_t$ has the preserved norm one by construction.

We begin with the above ansatz in Stratonovich form:
\begin{align}
\label{eqn:ansatz}
    \dd \psiqsd = a^S(\psiqsd)\,\dd t+\sum_{j=1}^{d} g_{j,\theta}(\psiqsd)\circ\dd W_j,\qquad 
\end{align}
with the Itô–Stratonovich correction term, 
\begin{align*}
    a^S(\psiqsd) = a^I(\psiqsd) -\frac{1}{2}\sum_j \RGD{g_{j,\theta}}{\psiqsd}{g_{j,\theta}(\psiqsd)}.
\end{align*}
We adopt the Stratonovich form in \eqref{eqn:ansatz} because the ordinary derivative rule applies similar to ODEs, which is convenient for the low-rank projection below.

\subsection{Motivation and setup}

For a bipartite quantum system whose sub-systems have the dimension $m$ and $n$ respectively, the wave function $\psiqsd$ can be equivalently represented by a matrix $\matqsd$:
\begin{align*}
    \psiqsd = \vect(\matqsd),\qquad \matqsd \in \mathbb{C}^{m\times n},\qquad N=mn.
\end{align*}
Therefore, finding an \enquote{optimal} low-rank dynamics for $\psi$ can be formulated as finding a low-rank SDE dynamics for the matrix $\matlr \in \mathbb{C}^{m\times n}$.
When there is no noise term, namely, for matrix ODEs, Koch and Lubich proposed the dynamical low-rank approximation (DLRA), which shows how each SVD decomposed elements evolve over time \cite{koch2007dynamical} in a locally optimal way. The benefit of this framework is that one can directly evolve different components in a coupled way, so that the low-rank structure is continuously preserved, independent of the numerical discretization schemes used to approximate the matrix ODE. A similar idea was used to develop the dynamically optimal deterministic dynamics of Lindblad equation in \cite{le_bris_low-rank_2013} for which they also additionally considered the trace-preservation.

Inspired by these works, we will derive a coupled stochastic system $(U, S, V)$ for $\matlr = U S V^\transpose$ so that it automatically preserves the low-rank structure while also minimizes the local error in a certain sense. Since in our setup, the matrix $\matlr$ is a representation of the normalized wave function, it is natural to consider the following low-rank manifold with embedded physical structures
\begin{align*}
\mathcal{M}_r = \big\{ \matlr \in \mathbb{C}^{m\times n}:\ \text{rank}(\matlr) = r,\ \norm{\matlr}_{\fro} = 1 \big\}
\end{align*}
is described in the form of a triplet $(U,S,V)$,
\begin{align*}
    \matlr = USV^\transpose,\qquad U\in \mathbb{C}^{m\times r},\qquad S\in \mathbb{C}^{r\times r},\qquad V\in \mathbb{C}^{n\times r},
\end{align*}
subject to $U,V$ coming from the complex Stiefel manifold \cite{edelman1998geometry}, and $S$ is invertible with the Frobenius norm constraint
\begin{align}
\label{eqn::constraint}
   U^\dagger U =I_r,\qquad V^\dagger V = I_r, \qquad  \norm{S}_{\fro}=1.  
\end{align}
Note that the constraint $1 = \norm{\psiqsd}$ can be expressed as  $\norm{\mat{(\psiqsd)}}_{\fro} = \norm{S}_{\fro} = 1$.
We remark that our matrix decomposition here differs from previous works \cite{le_bris_low-rank_2013,le2015adaptive,cao_stochastic_2018}, and the matrix form here comes from a bipartite quantum system rather than the density matrix itself, and the norm-preservation condition is imposed at the level of wave functions.

\subsection{Dynamical low-rank approximation with norm-preservation}

The basic idea of DLRA in \cite{koch2007dynamical} for an ODE dynamics $\dd \matode = \dynF(\matode) \dd t$ is to find closest tangent velocity $\delta \matode \in T_{\matode} \mathcal{M}_r$ compared to the true velocity $\dynF(\matode)$:
\begin{align}
\label{eqn:mini}
    \min_{\delta \matode \in T_{\matode} \mathcal{M}_r} \norm{ \delta \matode - \dynF(\matode) }_\fro.
\end{align}
The characterization of the tangent space can be achieved via differentiating each components. Following \cite{koch2007dynamical}, the element $\delta \matode$ in the tangent space $T_{\matode} \mathcal{M}_r$ can also be described by a triple $({\delta U},{\delta S},{\delta V}) $,
\begin{align*}
    \delta \matode  = (\delta U)SV^\transpose+ U (\delta S) V^\transpose+ US (\delta V)^\transpose,
\end{align*}
where {we additionally impose} the standard orthogonal constraint for ${\delta U},{\delta V}$ similar to \cite{koch2007dynamical}, and the norm-preservation constraint of $\norm{S}_\fro = 1$,
\begin{align}
\label{eqn:gauge}
    U^\dagger {\delta U}=0,\qquad V^\dagger {\delta V} = 0, \qquad\Re\Tr(S^\dagger {\delta S}) = 0.
\end{align}

 \begin{proposition}
 \label{Thm:project}
 Assume that $\matode = USV^\transpose \in \mathcal{M}_r$, $U^\dagger U = I$, $V^\dagger V = I$ and $S$ is invertible. Under \eqref{eqn:gauge}, the optimization problem \eqref{eqn:mini} has a unique minimizer 
    \begin{align*}
        \delta\matode = {\delta U}SV^\transpose+U {\delta S}V^\transpose+US {\delta V}^\transpose =: \Pi_{\matode} \dynF(\matode), 
    \end{align*}
    where
    \begin{align*}
    \begin{aligned}
   & {\delta U}  = P_U^{\perp} \dynF(\matode) \bar{V}S^{-1}, \qquad
   {\delta V} = P_{V}^{\perp} \dynF(\matode)^\transpose \bar{U}(S^{-1})^\transpose,\\
    & {\delta S} = U^\dagger \dynF(\matode) \bar{V} - \mu S , \qquad
\mu =\Re\Tr(\matode^\dagger \dynF(\matode)).
   \end{aligned}
    \end{align*}
 The residual is $\dynF(\matode)-\Pi_{\matode} \dynF(\matode) = P_U^{\perp} \dynF(\matode) P_{\bar{V}}^{\perp} + \mu \matode$.
 \end{proposition}

This result is similar to Proposition 2.1 in \cite{koch2007dynamical}; the major difference is the correction term $\mu$ which helps to preserve the physical structure, which also draws inspiration from \cite{le_bris_low-rank_2013}. A self-contained proof is provided in Appendix \ref{prf:odeans}.
Note that $\mu$ only use the real part of the trace, so the project operator $\Pi_\matode$ is just linear for real coefficients. The residual consists of two parts. The former term $P_U^{\perp} \dynF(\matode) P_{\bar{V}}^{\perp}$ vanishes when $\dynF$ lies in the range space of $U$ (or $\dynF^\dagger$ in the range space of $\bar{V}$), and particularly, this holds at full rank $r= \min{(m,n)}$. If the original dynamics $\dd \matode = \dynF(\matode)\ \dd t$ itself preserves the norm $\norm{\matode}_\fro \equiv 1$ at full-rank $\matode$, then $\mu = 0$; therefore, the above residual is consistent in the sense that the residual will vanish for the full-rank case.
For later convenience, for any $\matode = U S V^\transpose$, we define for every $Y\in\mathbb{C}^{m\times n}$ the following operators
\begin{align}
\label{eq::res}
    \Pi_{\matode} Y = Y - \residual{\matode}{Y} - \mu_Y \matode,
    \qquad \residual{\matode}{Y} := P_U^{\perp} Y P_{\bar V}^{\perp}, \qquad \mu_Y := \Re\Tr(\matode^\dagger Y).
\end{align}

\subsection{Projected low-rank QSD dynamics}

Since Stratonovich SDE has the similar derivative rule with ODE, we can easily generalize the above low-rank ODE dynamics to low-rank SDE. Next we will discuss how the QSD in Stratonovich form \eqref{eqn:ansatz} can be converted into the low-rank dynamics. 
Let its matricization version be 
\begin{align}
\label{eqn::stratonovich_X}
    \dd \matqsd = A(\matqsd) \dd t + \sum_{j=1}^d G_{j,\theta}(\matqsd) \circ \dd W_j, 
\end{align}
where $\matqsd = \mat(\psiqsd)$, $A = \mat(a^S)$, $G_{j,\theta} = \mat\big(g_{j,\theta}\big)$. The details of the matrix form can be found in Appendix~\ref{subsec::matrix_form}.

\begin{proposition}
\label{thm::local_sde}
    Denote the projection low-rank dynamics of $\matqsd$ \eqref{eqn::stratonovich_X} as $\matlr$ with decomposition $\matlr = U S V^\transpose$. Assume that the same condition as in \propref{Thm:project} holds. Then $\matlr$ can be written as the following, 
    \begin{align}
        \label{eqn:projsde}
        \dd \matlr = \Pi_{\matlr} A(\matlr)\dd t + \sum_{j=1}^d \Pi_{\matlr} G_{j,\theta}(\matlr) \circ \dd W_j ,
    \end{align}
    where each components evolve according to
    \begin{align}
    \label{eqn::sde_component}
    \left\{
    \begin{aligned}
        \dd U &= {\delta U}_0\ \dd t +\sum_{j=1}^d e^{i\theta_j}{\delta U}_j \circ \dd W_j, \\
        \dd S &= {\delta S}_0\ \dd t +\sum_{j=1}^d e^{i\theta_j}{\delta S}_j \circ \dd W_j, \\
        \dd V &= {\delta V}_0\ \dd t +\sum_{j=1}^d e^{i\theta_j}{\delta V}_j \circ \dd W_j,
        \end{aligned}\right.
    \end{align}
    with all coefficients are evaluated at the current state $\matlr \in \mathcal{M}_r$.  For the drift terms,
\begin{eqnarray*}
    & \delta U_{0} = P_U^{\perp} A(\matlr) \bar{V}S^{-1},\qquad & \delta V_{0} = P_V^{\perp} A(\matlr)^\transpose \bar{U}(S^{-1})^\transpose, \\
    & \delta S_{0} = U^\dagger A(\matlr) \bar{V} - \mu_{0} S,\qquad & \mu_{0} = \Re\Tr(\matlr^\dagger A(\matlr)),
\end{eqnarray*}
and for diffusion terms with $j=1,\dots,d$,
\begin{eqnarray*}
    & \delta U_{j} = P_U^{\perp} G_{j}(\matlr) \bar{V}S^{-1},\qquad & \delta V_{j} = P_V^{\perp} G_{j}(\matlr)^\transpose \bar{U}(S^{-1})^\transpose, \\
    & \delta S_{j} = U^\dagger G_{j}(\matlr) \bar{V},  \qquad & \mu_{j} = \Re\Big\{e^{i \theta_j} \Tr\big(X^\dagger G_{j}(\matlr)\big)\Big\}=0.
\end{eqnarray*}
\end{proposition}
\propref{thm::local_sde} follows directly from the Stratonovich's product rule such that the coefficient formulas can be straightforwardly obtained by applying the Proposition \ref{Thm:project} on both drift  and diffusion individually.
The proof is postponed to Appendix \ref{app::sde_lowrank}. Evolving the above coupled SDE systems by factors $(U,S,V)$ costs only $\mathcal{O}\big((m+n)r\big)$ in memory, which provides a large memory reduction compared to the dense representation for the bipartite wave function.
Next we provide an error bound for such a low-rank dynamics, drawing inspirations from \cite{koch2007dynamical}.
\begin{proposition}[Error bound]
\label{prop:stopped_error}
Let $\matqsd_t$ be the solution of the (dense) SDE \eqref{eqn::stratonovich_X} (and its associated wave function $\psiqsd_t$ follows \eqref{eqn:ansatz}) and let $\matlr_t$  the projected low-rank SDE \eqref{eqn:projsde} and denote its wave function form as $\psilr_t$ (namely, vectorized expression). Assume that $\matqsd_t$, $\matlr_t$ are driven by the same Wiener process and the same phases $\theta_j$, and suppose that they have the same initial condition at time zero. Furthermore, assume that all $L_j$ are one-sided Lindblad operators (namely, they only acts on one-subsystem only).  
Then, for $0\leq t\leq T$,
\begin{align*}
\frac{1}{2} \mathbb{E}  \norm\big{ \ketbra{\psiqsd_t} - \ketbra{\psilr_t}}_1 =&\ \mathbb{E}\big[\norm{ \matqsd_{t} - \matlr_t }^2_\fro \big] \leq  \int_{0}^T e^{K(t-s)}\mathbb{E}\Big[\norm{\residual{\matlr_s}{H\newprod \matlr_s}}^2_{\fro} \Big],
\end{align*}
where $K = 1 + 26\sum_j\norm{L_j}_\fro^2$.
\end{proposition}

The proof is given in Appendix \ref{prf:stopped_error}.
Under the assumption of shared Wiener process and phases, we extract the error caused by the tangent space projection, and for one-sided Lindblad operators, the only explicit source is the Hamiltonian residual; cf.~\eqref{eq::res} for its definition. Here we remark that the above error is stated for the strong error's sense; it remains open how to obtain a simple quantification for the weak error.

\section{Dynamically Optimal Selection of Phases}
\label{sec:3}

Since the low-rank dynamics above provides a biased estimate of the observable, we need to consider the influence of both the bias and the variance, which depend on the choice of the unraveling scheme.
The goal in this section is to exploit the non-uniqueness of the unraveling schemes to reduce the bias and then the variance. In Section \ref{sec::optimal_phase_bias}, we will estimate the local growth rate of the bias for the general case to obtain the optimal phase (see \propref{thm:biaspha} for details).
In Section \ref{sec::optimal_phase}, we consider one-sided Lindblad operator for which the bias does not depend on the phase for the low-rank SDE dynamics \eqref{eqn::sde_component}; we then turn to consider the growth rate of the variance for a given observable $O$, and derive the dynamically optimal value of the phase (see \propref{thm:phase} below).

\subsection{Optimizing the growth rate of the bias}
\label{sec::optimal_phase_bias}

Let $\psiqsd_t = \vect\big(\matqsd_t\big)$ be the solution of the full QSD \eqref{eqn::stratonovich_X} and $\psilr_t = \vect\big(\matlr_t\big)$ for that of the projected SDE \eqref{eqn:projsde}, both started from the same state $\psi_0$. The associated density matrices are defined as 
\begin{align*}
    \rho_t = \mathbb{E}\big[\psiqsd_t \psiqsd_t^\dagger\big],\qquad \rholr_t = \mathbb{E}\big[\psilr_t \psilr_t^\dagger\big],
\end{align*}
The next result discusses the local growth of the bias.

\begin{lemma}[Local growth of bias of the density matrix]
\label{lemma:dm}
Suppose that the full QSD $\psiqsd_t$ and low-rank QSD $\psilr_t$ \eqref{eqn:projsde} start from the same fixed state $\psiqsd_0 \equiv \psilr_0$ on the manifold.  We assume that $\theta_j$ are fixed on $[0,\dd t)$.
\begin{itemize}
\item In general, one has
\begin{align*}
\begin{aligned}
   \dot{\rholr}_0 - \dot{\rho}_0  =  -\sum_{j=1}^d (e^{2i\theta_j}q_j \psilr_0^\dagger +e^{-2i\theta_j
    } \psilr_0 q_j^\dagger) + C_r,   
\end{aligned}
\end{align*}
where $C_r$, $q_j$ are phase independent; see details in \eqref{eqn::Cr_r0_qj} in Appendix \ref{prf:dm} .

\item If we additionally assume that $L_j$ only acts on one sub-system (namely, its action is one-sided), then $q_j = 0$. Then the local growth rate of the difference of the density matrix is independent of $\theta_j$. 
\end{itemize}
\end{lemma}

The proof is provided in Appendix \ref{prf:dm}. \lemref{lemma:dm} identifies the phase-independent  and phase-dependent parts for the local growth rate of the error at the density-matrix level. This decomposition illuminates how the phase degree of freedom could be utilized. For general Lindblad operators, we choose the phases to reduce the above local bias, which leads \propref{thm:biaspha}.

\begin{proposition}[Dynamically optimal phases for reducing the bias]
\label{thm:biaspha}
    Under the same assumption of \lemref{lemma:dm} (in particular, $\theta_j$ is assumed to be locally piecewise constant), 
    for general Lindblad operators $L_j$, one has 
    \begin{align*}
    \begin{aligned}
        \norm{ \dot{\rholr}_0 - \dot{\rho}_0}_\fro^2 =& \norm{C_r }^2_{\fro} + 2\sum_{j=1}^d \norm{q_j}^2 \\
        & - 4\sum_{j=1}^d \Re\big(e^{2i\theta_j} \inner{\psilr_0}{C_r q_j} \big) + 2 \sum_{j \neq k} \Re\big(e^{2i(\theta_j-\theta_k)} \inner{q_k}{q_j}\big),
        \end{aligned}
    \end{align*}
and every stationary point $\{\theta_j\}_{j=1}^d$ satisfies 
\begin{align}
\label{eq:statphase}
\Im(e^{2i\theta_j}w_j)=0, \qquad  w_j = \inner{\psilr_0}{C_r q_j} -\sum_{k:\ k\neq j} e^{-2i\theta_k} \inner{q_k}{q_j},    
\end{align}
If $q_j \neq 0$, then $$\theta_j = -\frac{1}{2}\arg w_j (\bmod\ \pi/2).$$
For uniqueness, the branch is chosen so that $\Re(e^{2i\theta_j} w_j)> 0$. 
\end{proposition}

The proof is provided in Appendix \ref{prf:biaspha}. If there is only one $L_j$ acting on both sub-systems, then the minimizer is simply $-\frac{1}{2}\arg(\inner{\psilr_0}{C_r q_j})\ (\bmod\ \pi/2)$. This situation consists of many 1D dissipative chain models. 
If any $L_j$ is one-sided (e.g., locally dissipative models), then the corresponding $q_j = 0$ as mentioned above, so the rate of bias is independent of these terms, which leads into optimizing the variance in the next subsection.

\subsection{Optimizing the growth rate of the variance}
\label{sec::optimal_phase}

As discussed above, for the one-sided Lindblad operators, the leading-order term of the bias at the density matrix level is independent of the phases, even though the bias itself does not vanish. Therefore, we turn to exploit these phase degrees of freedom to reduce the fluctuation of estimating the observed value $\langle O\rangle_{\psilr} = \inner{\psilr}{O \psilr}$, where $O$ is the observable. The variance over the ensemble is
\begin{align*}
    \mathrm{Var}_O = \mathbb{E}\left[ \inner{\psilr}{O\psilr} ^{2}\right] - \abs{\Tr\big(O\rholr\big)}^{2}.
\end{align*}
Since the growth rate of the bias does not depend on the phase (at leading order) under the one-sided assumption, minimizing the phase-dependent part of the local variance-growth rate is equivalent to minimizing the second-moment \cite{cao2026dynamically}. 
Our goal is therefore to minimize the following growth rate
\begin{align}
\label{eqn:rate}
    \min_{\{\theta_j\} }\, \frac{\dd}{\dd t}\,\mathbb{E}\left[ \langle O\rangle_{\psilr_t}^{2}\right],
\end{align}
for those $\theta_j$ associated with $L_j$ acting on one subsystem only.

\begin{proposition}[Dynamically optimal phases for reducing the variance]
\label{thm:phase}
 We consider the projected low-rank dynamics, and assume all $L_j$ are one-sided. 
Then the growth rate in \eqref{eqn:rate} takes the following form:
\begin{align}
\label{eqn:ratej}
    \frac{\dd}{\dd t} \left.\mathbb{E} \big[\langle O\rangle_{\psilr_t}^2\big] \right|_{t=0} = C_0 +4\sum_{j=1}^d \mathbb{E} \big(\Re(e^{i\theta_j}Z_j ) \big)^2  ,
\end{align}
where $Z_j(\matlr) = \langle O \newprod \matlr, G_j(\matlr)\rangle_\fro$, $G_j = \mat(g_j)$, and the detailed expression of phase-independent $C_0$ can be found in the Appendix \ref{prf:phase}.
Furthermore, if $Z_j \neq 0$, the minimizer of \eqref{eqn:ratej} is $\theta_j^* = \frac{\pi}{2}-\arg Z_j (\bmod\ \pi)$.

\end{proposition}

The proof is given in Appendix \ref{prf:phase}. This result provides a local-in-time optimal phase for the  growth rate of the second-moment.
With both \propref{thm:biaspha} and \propref{thm:phase}, the phase optimization criterion can be clearly identified. We can classify all Lindblad operators $L_j$ into two categories: two-sided and one-sided. Two-sided operators that cross the bipartite boundary influence the bias and therefore their phases are optimized using \propref{thm:biaspha}, while the remaining one-sided operators influence only the variance of the observable and are thus optimized by \propref{thm:phase}.

\section{Numerical experiments}

We demonstrate the feasibility and efficiency of the low-rank Stratonovich QSD dynamics, and show how the phase optimization can assist with error reduction with finite samples. We also use the classical QSD in dense representation as the baseline method \cite{gisin1992quantum}. 
In all experiments, we divide the $\numq$-qubit 1D chain into equally-sized subsystems at the center with $m = n =\sqrt{N} = 2^{\frac{\numq}{2}}$. Every Monte Carlo estimate uses the projector splitting integrator in \cite{lubich2014projector} with
$M$ trajectories $\psi_i$, which can avoid inversion of $S$. The
low-rank trajectories ensures fixed $r\ll m$ by embedding the initial state into the rank-r manifold as follows: a rank-1 state is padded with $r-1$ directions in the order of computational basis \cite{10.1137/15M1026791}. We report the root mean square error (RMSE) of the estimated expectation value of an observable $O$, 
\begin{align*}
    \text{RMSE} = \sqrt{\frac{1}{M}\sum_{i=1}^M\big(\langle O \rangle_{\psilr_i}-\langle O \rangle^\text{ref}}\big)^2,
\end{align*}
where $\langle O \rangle^\text{ref} $ is the reference ground-truth. We compare different stochastic unraveling schemes with shared Wiener processes.

\subsection{Boundary-driven XX chain}
\begin{figure}[htbp]
     \begin{subfigure}{0.48\textwidth}
         \centering
        \includegraphics[width=\textwidth]{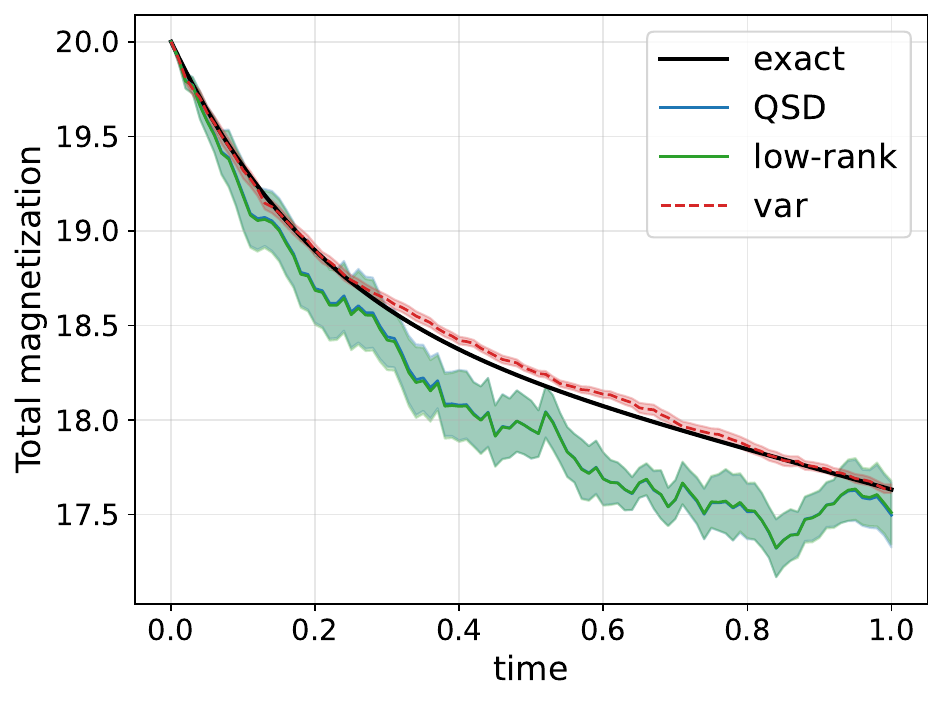}
    \caption{Observable $\sum_i \SZ{i}$.}
       \end{subfigure}
    \begin{subfigure}{0.48\textwidth}
        \centering
        \includegraphics[width=\textwidth]{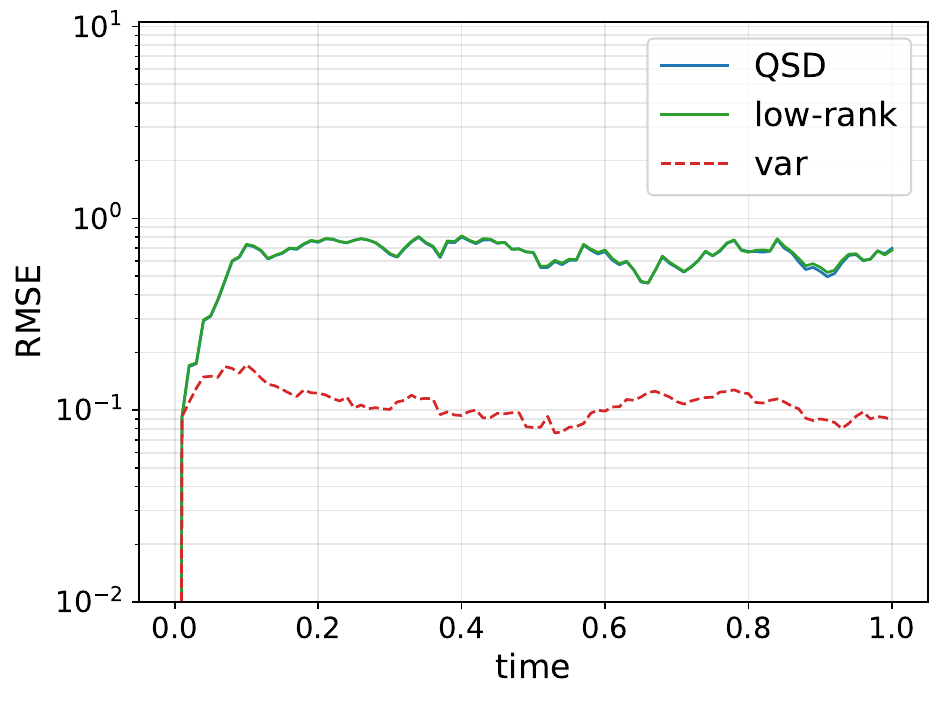}
    \caption{RMSE for $16$ trajectories.}
    \end{subfigure}
    \caption{Low-rank unraveling of the XX chain  \eqref{eqn:XX}, $T=1$, $J=0.5$, $h=1$, $\gamma=4$, $\delta t=0.01$, rank $r=4$, $\numq=20$ qubits, and sample size $M=16$ trajectories. The target observable is total magnetization $O=\sum_i \SZ{i}$. We use the exact and explicit solution \cite{SciPostPhys.14.5.112} to get a baseline reference of the original Lindblad equation \eqref{eqn:Lindblad}, "QSD" use the full standard QSD $\eqref{eqn:homo_qsd}$, "low-rank" uses \eqref{eqn:projsde} with fixed $\theta_j = 0$ and "var" uses the variance optimization phase $\theta_j$ in \eqref{eqn:ratej}.   }
    \label{fig:XX_err}
\end{figure}

The first model is the boundary-driven XX chain, which is exactly solvable by third quantization \cite{SciPostPhys.14.5.112}. The Hamiltonian is 
\begin{align}
\label{eqn:XX}
    H = -J \sum_{j=1}^{\numq-1} (\SX{j} \SX{j+1} + \SY{j} \SY{j+1}) - h \sum_{j=1}^{\numq} \SZ{j},
\end{align}
with boundary Lindblad operators 
\begin{align*}
    L_1 = \frac{3}{2}\sqrt{\gamma}\SP{1},\quad  L_2 = \frac{1}{2}\sqrt{\gamma}\SM{1}, \quad L_3 = \frac{3}{2}\sqrt{\gamma} \SP{\numq}, \quad L_4 = \frac{1}{2}\sqrt{\gamma} \SM{\numq},
\end{align*}
initialized in $\ket{00\cdots0} = \ket{0}^{\otimes \numq}$. In this example, all Lindblad operators act on one subsystem only, and are one-sided. These phases in \eqref{eqn:homo_qsd} are therefore selected using \propref{thm:phase} to only reduce the variance. Figure \ref{fig:XX_err} visualizes the total magnetization $O=\sum_i \SZ{i}$ and its RMSE along time with $T=1$ for classical QSD and for low-rank schemes with both fixed and variance-optimized phases \eqref{eqn:ratej}. The system consists of $\numq=20$ qubits, and our low-rank scheme only use $r = 4$. In the panel (a), the shaded bands indicate the range of mean $\pm 1$ standard deviation. Since we used shared Wiener process (using the same seed), the curves for low-rank and QSD are highly overlapping, which suggests that low-rank approximation is accurate for this setting.

Figure~\ref{fig:XX_err} reveals the advantage of our low-rank unraveling scheme. Firstly, even without phase optimization, the low-rank scheme can accurately capture the dynamics of the total magnetization by the QSD, and achieves a comparable RMSE with a substantially lower memory cost; the rank is just $r=4$ and the total memory for the low-rank scheme is $\mathcal{O}(r \sqrt{N})$ which is much smaller than $\mathcal{O}(N)$ for the dense representation ($N = 2^{20}$ here). 
The bias is very small and the variance of the low-rank scheme is close to the full QSD. 
Secondly, the variance-optimized phases in \propref{thm:phase} significantly reduce the fluctuations of the observable in this example, and leads to a large reduction in RMSE. 
In this example, the variance reduction by phase optimization can compensate for the bias in low-rank projection, thereby enabling our method to outperform full QSD with a small trajectory budget.

\subsection{XXZ chain with bond dephasing noise}

\begin{figure}[htbp]
     \begin{subfigure}{0.48\textwidth}
         \centering
        \includegraphics[width=\textwidth]{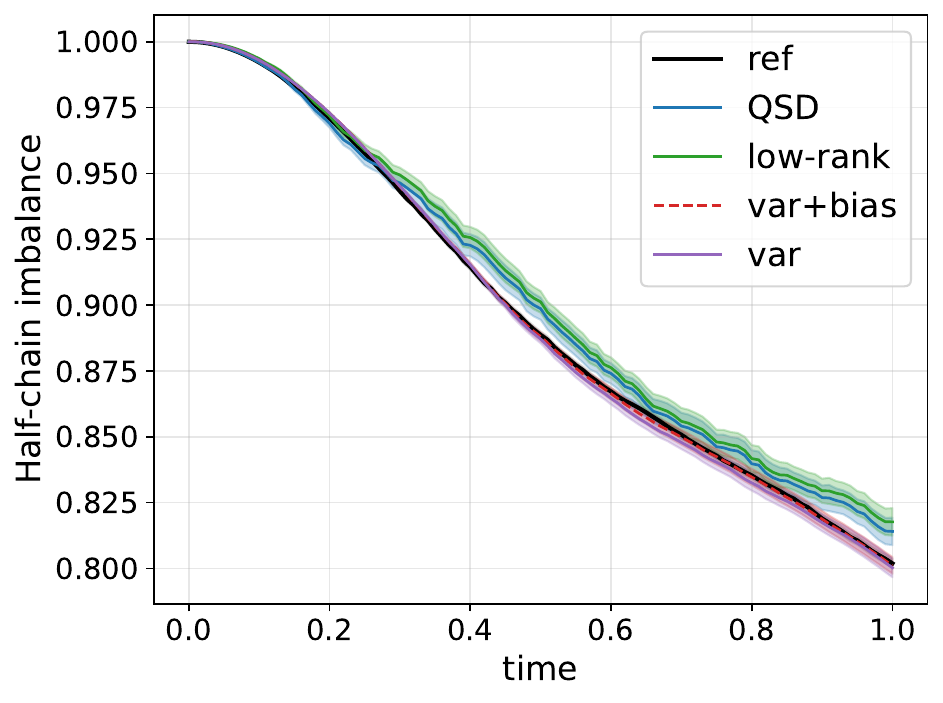}
    \caption{Observable $O = \frac{1}{\numq}\big( \sum_{i \le \frac{\numq}{2}} \SZ{i}  - \sum_{i > \frac{\numq}{2}}  \SZ{i} \big)$.}
    \end{subfigure}
    \begin{subfigure}{0.48\textwidth}
        \centering
        \includegraphics[width=\textwidth]{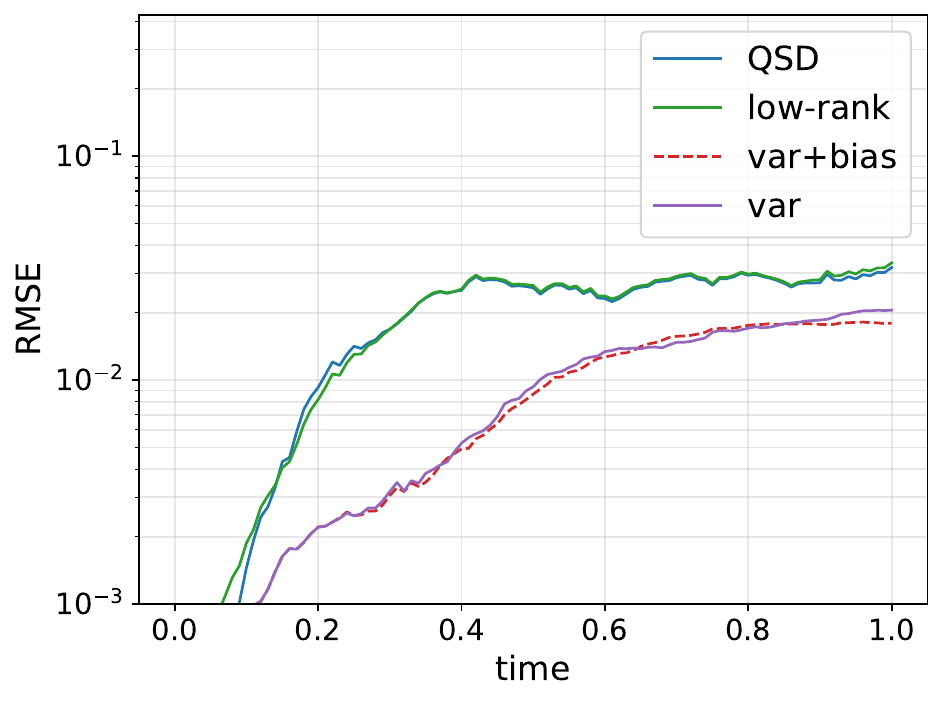}
    \caption{RMSE for $32$ trajectories.}
    \end{subfigure}
    \caption{Low-rank unraveling of the XXZ chain \eqref{eqn:xxz}, $T=1$, $J=1$, $h=1$, $\Delta = 0.6$, $\gamma=0.05$, $\delta t=0.01$, rank $r=8$, $\numq=20$ qubits, and sample size $M=32$ trajectories. The observable is half-chain imbalance. Here "ref" means the reference solution by standard QSD \eqref{eqn:homo_qsd} using 512 trajectories. "var+bias" applies the bias optimization \eqref{eq:statphase} for the two-sided operator and variance optimization \eqref{eqn:ratej} for one-sided ones, and "var" only applies the variance optimization \eqref{eqn:ratej}. "QSD", "low-rank", "var", and "var+bias" share the same Wiener process.}
    \label{fig:xxz_err}
\end{figure}

The second model is the XXZ chain,
\begin{align}
\label{eqn:xxz}
    H=-J\sum_{j=1}^{\numq-1}\big(\SX{j} \SX{j+1} + \SY{j} \SY{j+1}+\Delta  \SZ{j} \SZ{j+1}\big)-h\sum_{j=1}^{\numq} \SZ{j},
\end{align}
with Lindblad operators 
$L_j=\sqrt{\gamma} \SZ{j}\SZ{j+1}$, and the initial state is a domain-wall state $\ket{0\cdots01\cdots1} = \ket{0}^{\otimes\numq/2} \ket{1}^{\otimes\numq/2}$. 
For this example, there is a two-sided operator $L_{\numq/2} = \sqrt{\gamma} \SZ{\numq/2}\SZ{\numq/2+1}$, which is the only operator that we apply the bias-optimized phase in \propref{thm:biaspha}; all other phases associated with one-sided operators uses the variance-optimized choice in  \propref{thm:phase}. The $\Delta$ in \eqref{eqn:xxz} is the anisotropy parameter, and it measures the relative strength of longitudinal coupling versus the coupling in the transverse direction.
We choose the half-chain imbalance as the observable, {$O = \frac{1}{\numq}\big( \sum_{i \le \frac{\numq}{2}} \SZ{i}  - \sum_{i > \frac{\numq}{2}}  \SZ{i} \big)$} 
\cite{PhysRevB.96.195151}.
The results for this model are visualized in Figure \ref{fig:xxz_err}.
Unlike the boundary-driven XX chain model,  this model has no simple exact solution. Instead, we use an ensemble average of full-state QSD with $512$ trajectories as the reference solution.

Figure \ref{fig:xxz_err} compares the half-chain imbalance and its RMSE along time with $T=1$ for classical QSD and for low-rank schemes with different phase optimization schemes. The system consists of $\numq=20$ qubits, and our low-rank scheme only uses $r = 8$, which can not only saves storage cost but also reduce the runtime in this setting.
Variance optimization alone already yields a visible improvement over the fixed phase low-rank scheme. The bias optimization only makes marginal additional improvements for this example.

\section{Conclusion and outlook}

We have developed a low-rank manifold-constrained framework for stochastic unraveling schemes of Lindblad equations that combines norm-preserving with local-in-time optimized phases. 
More specifically, by expressing the wave function for a bipartite system $\psiqsd$ as a matrix $\matqsd$ and evolving the SVD components of $\matlr=USV^\transpose$ following a coupled stochastic process \eqref{eqn::sde_component}, the low-rank scheme preserves the orthogonality of $U, V$, and normalization of the wave function.
The local error analysis in \lemref{lemma:dm} provides a strategic way to optimize the phase for our developed low-rank dynamics: phases associated with two-sided Lindblad operators are chosen to reduce the local growth of the bias (see \propref{thm:biaspha}), whereas phases associated with one-sided Lindblad operators are used to minimize the local growth rate of the variance (see \propref{thm:phase}). Numerical experiments on the XX chain and the XXZ chain show that the phase optimization largely reduces observable's RMSE.
In this work, we only consider the bipartite system only, and it would be interesting to extend it to a finite-partitioned many-body quantum system, by generalizing the stochastic dynamics on the low-rank matrix representation to tensor networks.

\section*{Acknowledgment}

This work was supported by Shanghai Pilot Program for Basic Research, NSFC grant No. 12341104, and Shanghai Jiao Tong University 2030 Initiative.

\bibliographystyle{abbrvnat}
\bibliography{ref.bib}

@article{verstraete2008matrix,
  title={Matrix Product States, Projected Entangled Pair States, and Variational Renormalization Group Methods for Quantum Spin Systems},
  author={Verstraete, F. and Murg, V. and Cirac, J. I.},
  journal={Advances in Physics},
  volume={57},
  number={2},
  pages={143--224},
  year={2008},
  doi = {10.1080/14789940801912366}
}

@article{plenio1998quantum,
  title={The Quantum-jump Approach to Dissipative Dynamics in Quantum Optics},
  author={Plenio, M. B. and Knight, P. L.},
  journal={Reviews of Modern Physics},
  volume={70},
  number={1},
  pages={101},
  year={1998},
  doi = {10.1103/RevModPhys.70.101}
}

@article{lacroix2005optimizing,
  title={Optimizing Stochastic Trajectories in Exact Quantum-jump Approaches of Interacting Systems},
  author={Lacroix, Denis},
  journal={Physical Review A},
  volume={72},
  number={1},
  pages={013805},
  year={2005},
  doi = {10.1103/PhysRevA.72.013805}
}

@article{lindblad1976generators,
  title={On the Generators of Quantum Dynamical Semigroups},
  author={Lindblad, G.},
  journal={Communications in Mathematical Physics},
  volume={48},
  number={2},
  pages={119--130},
  year={1976},
  doi = {10.1007/BF01608499}
}

@article{gorini1976com,
    author = {Gorini, Vittorio and Kossakowski, Andrzej and Sudarshan, E. C. G.},
    title = {Completely Positive Dynamical Semigroups of {$N$}‐level Systems},
    journal = {Journal of Mathematical Physics},
    volume = {17},
    number = {5},
    pages = {821-825},
    year = {1976},
    doi = {10.1063/1.522979},
}

@article{dalibard1992wave,
  title={Wave-function Approach to Dissipative Processes in Quantum Optics},
  author={Dalibard, Jean and Castin, Yvan and M{\o}lmer, Klaus},
  journal={Physical Review Letters},
  volume={68},
  number={5},
  pages={580},
  year={1992},
  doi = {10.1103/PhysRevLett.68.580}
}

@article{dum1992monte,
  title={{Monte} {Carlo} Simulation of the Atomic Master Equation for Spontaneous Emission},
  author={Dum, R. and Zoller, P. and Ritsch, H.},
  journal={Physical Review A},
  volume={45},
  number={7},
  pages={4879},
  year={1992},
  doi = {10.1103/PhysRevA.45.4879}
}

@article{gisin1992quantum,
  title={The Quantum-state Diffusion Model Applied to Open Systems},
  author={Gisin, Nicolas and Percival, Ian C},
  journal={Journal of Physics A: Mathematical and General},
  volume={25},
  number={21},
  pages={5677--5691},
  year={1992},
  doi = {10.1088/0305-4470/25/21/023}
}

@book{percival1998quantum,
  title={Quantum State Diffusion},
  author={Percival, Ian},
  year={1998},
  publisher={Cambridge University Press},
}

@article{sander2025large,
  title={Large-scale Stochastic Simulation of Open Quantum Systems},
  author={Sander, Aaron and Fr{\"o}hlich, Maximilian and Eigel, Martin and Eisert, Jens and Gel{\ss}, Patrick and Hinterm{\"u}ller, Michael and Milbradt, Richard M and Wille, Robert and Mendl, Christian B},
  journal={Nature Communications},
  volume={16},
  number={1},
  pages={11074},
  year={2025},
  doi = {10.1038/s41467-025-66846-x}
}

@article{lubich2014projector,
  title={A Projector-splitting Integrator for Dynamical Low-rank Approximation},
  author={Lubich, Christian and Oseledets, Ivan V},
  journal={BIT Numerical Mathematics},
  volume={54},
  number={1},
  pages={171--188},
  year={2014},
  doi = {10.1007/s10543-013-0454-0}
}

@article{koch2007dynamical,
  title={Dynamical Low-rank Approximation},
  author={Koch, Othmar and Lubich, Christian},
  journal={SIAM Journal on Matrix Analysis and Applications},
  volume={29},
  number={2},
  pages={434--454},
  year={2007},
  doi = {10.1137/050639703}
}

@article{le2015adaptive,
  title={Adaptive Low-rank Approximation and Denoised {Monte} {Carlo} Approach for High-dimensional {Lindblad} Equations},
  author={Le Bris, C. and Rouchon, P. and Roussel, J.},
  journal={Physical Review A},
  volume={92},
  number={6},
  pages={062126},
  year={2015},
  doi = {10.1103/PhysRevA.92.062126}
}

@article{vovk2022entanglement,
  title={Entanglement-optimal Trajectories of Many-body Quantum {Markov} Processes},
  author={Vovk, Tatiana and Pichler, Hannes},
  journal={Physical Review Letters},
  volume={128},
  number={24},
  pages={243601},
  year={2022},
  doi = {10.1103/PhysRevLett.128.243601}
}

@article{cao2026dynamically,
  title={Dynamically Optimal Unraveling Schemes for Simulating {Lindblad} Equations},
  author={Cao, Yu and He, Mingfeng and Li, Xiantao},
  journal={Journal of Physics A: Mathematical and Theoretical},
  volume={59},
  number={16},
  pages={165301},
  year={2026},
  doi = {10.1088/1751-8121/ae5afd}
}

@article{kazashi2025dynamical,
  title={Dynamical Low-rank Approximation for Stochastic Differential Equations},
  author={Kazashi, Yoshihito and Nobile, Fabio and Zoccolan, Fabio},
  journal={Mathematics of Computation},
  volume={94},
  number={353},
  pages={1335--1375},
  year={2025},
  doi = {10.1090/mcom/3999}
}

@article{edelman1998geometry,
  title={The Geometry of Algorithms with Orthogonality Constraints},
  author={Edelman, Alan and Arias, Tom{\'a}s A and Smith, Steven T},
  journal={SIAM Journal on Matrix Analysis and Applications},
  volume={20},
  number={2},
  pages={303--353},
  year={1998},
  doi = {10.1137/S0895479895290954}
}

@article{zwolak2004mixed,
  title={Mixed-state Dynamics in One-dimensional Quantum Lattice Systems: A Time-dependent Superoperator Renormalization Algorithm},
  author={Zwolak, Michael and Vidal, Guifr{\'e}},
  journal={Physical Review Letters},
  volume={93},
  number={20},
  pages={207205},
  year={2004},
  doi = {10.1103/PhysRevLett.93.207205}
}

@article{verstraete2004matrix,
  title={Matrix Product Density Operators: Simulation of Finite-temperature and Dissipative Systems},
  author={Verstraete, F. and Garc{\'i}a-Ripoll, J. J. and Cirac, J. I.},
  journal={Physical Review Letters},
  volume={93},
  number={20},
  pages={207204},
  year={2004},
  doi = {10.1103/PhysRevLett.93.207204}
}

@article{weimer2021simulation,
  title={Simulation Methods for Open Quantum Many-body Systems},
  author={Weimer, Hendrik and Kshetrimayum, Augustine and Or{\'u}s, Rom{\'a}n},
  journal={Reviews of Modern Physics},
  volume={93},
  number={1},
  pages={015008},
  year={2021},
  doi = {10.1103/RevModPhys.93.015008}
}

@article{le_bris_low-rank_2013,
	title = {Low-rank Numerical Approximations for High-dimensional {Lindblad} Equations},
	volume = {87},
	doi = {10.1103/PhysRevA.87.022125},
	number = {2},
	journal = {Physical Review A},
	author = {Le Bris, C. and Rouchon, P.},
	year = {2013},
	pages = {022125},
}

@article{cao_stochastic_2018,
	title = {Stochastic Dynamical Low-rank Approximation Method},
	volume = {372},
	doi = {10.1016/j.jcp.2018.06.058},
	journal = {Journal of Computational Physics},
	author = {Cao, Yu and Lu, Jianfeng},
	year = {2018},
	pages = {564--586},
}

@article{albarelli_pedagogical_2024,
	title = {A Pedagogical Introduction to Continuously Monitored Quantum Systems and Measurement-based Feedback},
	volume = {494},
	doi = {10.1016/j.physleta.2023.129260},
	journal = {Physics Letters A},
	author = {Albarelli, Francesco and Genoni, Marco G.},
	year = {2024},
	pages = {129260},
}

@article{PhysRevB.96.195151,
  title = {Dynamics of the Spin-$\frac{1}{2}$ {Heisenberg} Chain Initialized in a Domain-wall State},
  author = {Misguich, Gr{\'e}goire and Mallick, Kirone and Krapivsky, P. L.},
  journal = {Physical Review B},
  volume = {96},
  issue = {19},
  pages = {195151},
  year = {2017},
  doi = {10.1103/PhysRevB.96.195151}
}

@article{10.1137/15M1026791,
author = {Kieri, Emil and Lubich, Christian and Walach, Hanna},
title = {Discretized Dynamical Low-Rank Approximation in the Presence of Small Singular Values},
year = {2016},
volume = {54},
number = {2},
doi = {10.1137/15M1026791},
journal = {SIAM Journal on Numerical Analysis},
pages = {1020–1038},
}

@book{breuer_theory_2007,
	title = {{The Theory of Open Quantum Systems}},
	publisher = {Oxford University Press},
	author = {Breuer, Heinz-Peter and Petruccione, Francesco},
	year = {2007},
	doi = {10.1093/acprof:oso/9780199213900.001.0001},
}

@incollection{alicki_introduction_2018,
	title = {Introduction to Quantum Thermodynamics: History and Prospects},
	doi = {10.1007/978-3-319-99046-0_1},
	booktitle = {Thermodynamics in the Quantum Regime: Fundamental Aspects and New Directions},
	publisher = {Springer},
	author = {Alicki, Robert and Kosloff, Ronnie},
	year = {2018},
	pages = {1--33},
}

@article{verstraete_quantum_2009,
	title = {Quantum Computation and Quantum-state Engineering Driven by Dissipation},
	volume = {5},
	doi = {10.1038/nphys1342},
	number = {9},
	journal = {Nature Physics},
	author = {Verstraete, Frank and Wolf, Michael M. and Ignacio Cirac, J.},
	year = {2009},
	pages = {633--636},
}

@article{SciPostPhys.14.5.112,
	title = {Exact Solution for the {Lindbladian} Dynamics for the Open {XX} Spin Chain with Boundary Dissipation},
	pages = {112},
	author = {Yamanaka, Kohei and Sasamoto, Tomohiro},
	journal = {SciPost Phys.},
	volume = {14},
	year = {2023},
	doi = {10.21468/SciPostPhys.14.5.112},	
}

@article{appelo_kraus_2025,
	title = {Kraus is king: {High}-order completely positive and trace preserving ({CPTP}) low rank method for the {Lindblad} master equation},
	volume = {534},
	doi = {10.1016/j.jcp.2025.114036},
	journal = {Journal of Computational Physics},
	author = {Appelö, Daniel and Cheng, Yingda},
	year = {2025},
	pages = {114036},
}

\appendix

\section{Proofs for Section \ref{section:lowrank}}

\subsection{Proof of \propref{Thm:project}}

\label{prf:odeans}
The proof is adapted from \cite{koch2007dynamical,le_bris_low-rank_2013}. Let us denote $T_ {\delta U} =  {\delta U}SV^\transpose$, $T_{\delta S} = U{\delta S}V^\transpose$, $T_ {\delta V}=U S ({\delta V})^\transpose$. It is obvious that under \eqref{eqn:gauge}, these three components are mutually orthogonal, namely, $\inner{T_ {\delta U}}{T_{\delta S}}_{\fro} = \inner{T_ {\delta U}}{T_ {\delta V}}_\fro = \inner{T_{\delta S}}{T_ {\delta V}}_\fro = 0$.
    We can clearly decompose $\dynF \equiv \dynF(\matode)$ by 
    \begin{align*}
        \dynF =  P_U^{\perp} \dynF P_{\bar{V}} +P_U \dynF P_{\bar{V}} + P_U \dynF P_{\bar{V}}^{\perp}+P_U^{\perp} \dynF P_{\bar{V}}^{\perp}.
    \end{align*}
    By expansion of the optimization problem \eqref{eqn:mini},
    \begin{align*}
    \begin{aligned}
        &\ \norm{T_ {\delta U} +T_{\delta S} +  T_ {\delta V} - \dynF }_\fro^2 \\
        =&\ \norm{T_ {\delta U}-  P_U^{\perp} \dynF P_{\bar{V}}}_\fro^2 + \norm{T_{\delta S} - P_U \dynF P_{\bar{V}}}_\fro^2 + \norm{T_ {\delta V} - P_U \dynF P_{\bar{V}}^{\perp}}_\fro^2 + \norm{P_U^{\perp} \dynF P_{\bar{V}}^{\perp}}_\fro^2.
    \end{aligned}
     \end{align*}
Then it is clear that the minimum is obtained when $T_{\delta U} = P_U^{\perp} \dynF P_{\bar{V}}$, and $T_ {\delta V} = P_U \dynF P_{\bar{V}}^{\perp}$.
We can already obtain terms ${\delta U}, {\delta V}$ from $T_ {\delta U},T_ {\delta V}$ as follows:
\begin{align*}
 {\delta U}&=T_ {\delta U}\bar VS^{-1}=P_U^{\perp} \dynF P_{\bar V}\bar VS^{-1}=P_U^{\perp} \dynF \bar VS^{-1},\\
 {\delta V}&=T_ {\delta V}^{\transpose}\bar U\,(S^{-1})^{\transpose} = P_V^{\perp} \dynF^{\transpose} (P_U)^{\transpose}\bar U\,(S^{-1})^{\transpose} = P_V^{\perp} \dynF^{\transpose}\bar U\,(S^{-1})^{\transpose}.
\end{align*}
Here we have used the fact that $P_{\bar V}\bar V=\bar V$ and
$(P_U)^{\transpose}\bar U=\bar U\,U^{\transpose}\bar U=\bar U$ by \eqref{eqn::constraint}.

Now we turn to finding the optimal ${\delta S}$, which needs to follow the additional norm-preservation constraint $\Re\Tr(S^\dagger {\delta S}) =0$ in \eqref{eqn:gauge}. 
The minimization problem is 
\begin{align*}
    & \min_{{\delta S}} \norm{T_{\delta S} - P_U \dynF P_{\bar{V}}}_\fro^2  = \min_{\delta S}\ \norm{{\delta S}-U^{\dagger} \dynF \bar V }_\fro^2 ,\\ 
    & \text{subject to}\ \  \Re\Tr(S^\dagger {\delta S}) =0.
 \end{align*}
By introducing the Lagrange multiplier, we consider $\norm{{\delta S}-U^{\dagger}F\bar V }_\fro^2  + \nu \Re\Tr(S^\dagger {\delta S}) $, where $\nu \in \mathbb{R}$. The KKT conditions are listed as follows: 
\begin{align*}
    0 =&\ 2 \Re \Tr\Big(\big({\delta S}-U^{\dagger} \dynF \bar V\big)^\dagger \eta\Big) + \nu \Re \Tr(S^\dagger \eta),\qquad \forall \eta,\\
    0 =&\ \Re\Tr(S^\dagger {\delta S}),
\end{align*}
where $\eta$ is the perturbation of $\delta S$. 
Since $\eta$ is arbitrary, we immediately know that ${\delta S} = U^{\dagger} \dynF \bar V -  \frac{\nu}{2} S$. Plugging this back into $\Re\Tr(S^\dagger {\delta S}) =0$, we get ${\nu}/{2} = \Re \Tr(S^\dagger U^\dagger \dynF \bar V) / \Tr\big(S^\dagger S\big) =\Re \Tr(\matode^\dagger \dynF)$. This completes the proof.

\subsection{Matrix form of Stratonovich-type unraveling scheme}
\label{subsec::matrix_form}

The original diffusion-type unraveling scheme \eqref{eqn:homo_qsd} was expressed in the wave function formalism. It is not hard to obtain that the matrix versions for drift and diffusion terms are
\begin{align}
\label{eq::mat}
\begin{aligned}
\mat\big(a^I (\psiqsd)\big) &= \Big(-i H - \frac12\sum_j\big(L_j^{\dagger}L_j-2 \ell_j^{*}L_j+\abs{\ell_j}^{2}\big)\Big) \newprod \matqsd, \qquad \matqsd = \mat(\psiqsd), \\
G_{j}(\psiqsd) &= \mat(g_{j}(\psiqsd)) = (L_j-\ell_j \unit ) \newprod \matqsd, \\
G_{j,\theta}(\psiqsd) &= \mat(e^{i \theta} g_{j}(\psiqsd)) = e^{i \theta} (L_j-\ell_j \unit ) \newprod \matqsd.
\end{aligned}
\end{align}
The scalar-valued function $\ell_j \equiv \ell_j(\matqsd)$ can also be expressed as
\begin{align}
\label{eq::ell_mat}
\ell_j(\matqsd) = \tr\Big(\matqsd^\dagger (L_j \newprod \matqsd)\Big).
\end{align}

Next we consider the Stratonovich-Ito correction term, and we need the following lemma:
\begin{lemma}
\label{lem:Dgg}
Suppose that $G_{j}$ is given as in \eqref{eq::mat}, then for any perturbation $\Delta$, we have
\begin{align}
\label{eqn:RGD_G}
    \RGD{G_j}{\matqsd}{\Delta} &= (L_j -\ell_j)\newprod \Delta  -\Tr(\matqsd^\dagger L_j \newprod \Delta) \matqsd-  \Tr (\Delta^\dagger L_j\newprod \matqsd) \matqsd.
\end{align}
Moreover, we can show that 
\begin{align}
\label{eqn::matG}
\begin{aligned}
\mat\Big(\RGD{g_{j,\theta}}{\psiqsd}{g_{j,\theta}(\psiqsd)}\Big)  =&\  i \RGD{\theta_j}{\matqsd}{G_{j,\theta}} G_{j,\theta} + e^{2 i \theta_j (\matqsd)} (L_j - \ell_j)^2 \newprod \matqsd \\
&\qquad + e^{2i\theta_j(\matqsd)}\Big( -\Tr\big(\matqsd^\dagger \Tj \big) \matqsd \Big)  - \norm{ G_j}_\fro^2\ \matqsd.
\end{aligned}
\end{align}
\end{lemma}

Finally, the drift term for the Stratonovich-type diffusion equation is simply
\begin{align}
A(\matqsd) = \mat\big(a^I (\psiqsd)\big)  - \frac{1}{2} \sum_{j} \mat\Big(\RGD{g_{j,\theta}}{\psiqsd}{g_{j,\theta}(\psiqsd)}\Big).
\end{align}

\begin{proof}[Proof of Lemma~\ref{lem:Dgg}]
By definition, 
\begin{align*}
\RGD{G_j}{\matqsd}{\Delta} =&\ \frac{\dd}{\dd \epsilon}\Big\rvert_{\epsilon=0}\ G_j(\matqsd + \epsilon \Delta) = \frac{\dd}{\dd \epsilon}\Big\rvert_{\epsilon=0}\ (L_j-\ell_j(\matqsd + \epsilon \Delta) \unit ) \newprod (\matqsd + \epsilon \Delta) \\
=&\ (L_j - \ell_j) \newprod \Delta - \Big(\frac{\dd}{\dd \epsilon}\Big\rvert_{\epsilon=0}\ \ell_j(\matqsd+\epsilon\Delta)\Big) \matqsd = \eqref{eqn:RGD_G}.
\end{align*}

Then we consider the following correction term
\begin{align*}
\RGD{g_{j,\theta}}{\psiqsd}{g_{j,\theta}(\psiqsd)} =&\ \frac{\dd}{\dd \epsilon}\Big\rvert_{\epsilon=0}\ g_{j,\theta} \big(\psiqsd + \epsilon g_{j,\theta}(\psiqsd) \big).
\end{align*}
Since expressing it in matrix form is a linear transformation, we know that
\begin{align*}
&\ \mat\Big(\RGD{g_{j,\theta}}{\psiqsd}{g_{j,\theta}(\psiqsd)}\Big) \\
=&\ \frac{\dd}{\dd \epsilon}\Big\rvert_{\epsilon=0}\ \mat\Big(g_{j,\theta} \big(\psiqsd + \epsilon g_{j,\theta}(\psiqsd) \big)\Big) \\
=&\ \frac{\dd}{\dd \epsilon}\Big\rvert_{\epsilon=0}\ e^{i \theta_j(\matqsd + \epsilon G_{j,\theta})} \Big( L_j - \tr\Big(\big(\matqsd+\epsilon G_{j,\theta}\big)^\dagger \big(L_j \newprod (\matqsd+\epsilon G_{j,\theta})\big)\Big) \newprod \big(\matqsd + \epsilon G_{j,\theta}\big) \\
\myeq{\eqref{eqn:RGD_G}}&\ i \RGD{\theta_j}{\matqsd}{G_{j,\theta}} G_{j,\theta} + e^{i \theta_j (\matqsd)} (L_j - \ell_j) \newprod G_{j,\theta} \\
&\qquad + e^{i \theta_j(\matqsd)} \Big(-\Tr(\matqsd^\dagger L_j \newprod G_{j,\theta}) \matqsd-  \Tr ((G_{j,\theta})^\dagger L_j\newprod \matqsd) \matqsd\Big)\\
\myeq{\eqref{eq::mat}}&\ i \RGD{\theta_j}{\matqsd}{G_{j,\theta}} G_{j,\theta} + e^{i \theta_j (\matqsd)} (L_j - \ell_j) \newprod G_{j,\theta} \\
&\qquad + e^{i \theta_j(\matqsd)} \Big(-e^{i \theta_j} \Tr(\matqsd^\dagger L_j \newprod (L_j -\ell_j) \newprod \matqsd) - e^{-i \theta_j} \Tr \Big(\big(L_j - \ell_j)\newprod \matqsd\big)^\dagger L_j\newprod \matqsd\Big) \Big) \matqsd \\
=&\  i \RGD{\theta_j}{\matqsd}{G_{j,\theta}} G_{j,\theta} + e^{2 i \theta_j (\matqsd)} (L_j - \ell_j)^2 \newprod \matqsd \\
&\qquad + e^{2i\theta_j(\matqsd)}\Big( -\Tr\big(\matqsd^\dagger \Tj \big) \matqsd \Big)  - \norm{ G_j}_\fro^2\ \matqsd.
\end{align*}
\end{proof}

\subsection{Proof of \propref{thm::local_sde}}
\label{app::sde_lowrank}

Since the Stratonovich SDE also follows the ordinary product rule just like ODEs, the proof for \propref{Thm:project} can be carried over without any modification. Since the operator $\Pi_{\matlr}$ is real-linear, the resulting SDE dynamics $\Pi_{\matlr} \big(A(\matlr) \dd t + \sum_{j=1}^d G_{j,\theta}(\matlr) \circ \dd W_j \big)$ is simply \eqref{eqn:projsde}. The component-wise dynamics is also straightforward to obtain, e.g., by \propref{Thm:project},
\begin{align*}
\dd U &= P_U^\perp \big(A(\matlr) \dd t + \sum_{j=1}^d G_{j,\theta}(\matlr) \circ \dd W_j \big) \bar V S^{-1} = \delta U_0\ \dd t + \delta U_j\circ \dd W_j, 
\end{align*}
and similar expressions can be derived for $S$ and $V$. 

The only subtlety to validate is that $\mu_j = 0$.  
For the diffusion terms, recall that $G_{j,\theta}(\matlr) = e^{i\theta_j} \big(L_j \newprod \matlr - \ell_j \matlr)$ by its definition and thus, 
\begin{align*}
    \mu_j &= \Re \Tr(\matlr^\dagger G_{j,\theta}(\matlr)) = \Re\Big\{ e^{i \theta_j}\ \Big(\Tr(\matlr^\dagger L_j \newprod \matlr)-\ell_j\Tr(\matlr^\dagger \matlr)\Big)\Big\} \\
    &=\Re\Big\{ e^{i \theta_j } \big(\ell_j - \ell_j \cdot 1\big) \Big\} = 0.
\end{align*}
The preservation of conditions \eqref{eqn::constraint} can be straightforwardly verified and is thus omitted here.

\subsection{Proof of \propref{prop:stopped_error}}
\label{prf:stopped_error}

In this part, we will prove the error estimate for our developed low-rank dynamics quantified by the averaged trace-distance, and the following quantities are equivalent
 \begin{align*}
 \frac{1}{2} \mathbb{E}  \norm\big{\ \ketbra{\psiqsd_t} - \ketbra{\psilr_t}\ }_1 =  \mathbb{E}\big[\norm{{\psiqsd}_{t} - \psilr_t }^2 \big] = \mathbb{E} \norm{\matqsd_t - \matlr_t}_\fro^2.
\end{align*}
The first equality comes from the relationship of the trace-distance and Fidelity for pure states, and the second equality comes from the isomorphism between bi-partite wave function and its matrix form.
We will prove that
\begin{align}
\label{eq:err_lr}
\mathbb{E}\big[\norm{ \matqsd_{t} - \matlr_t }^2_\fro \big] \leq\ \int_{0}^T e^{K(t-s)}\mathbb{E}\Big[\norm{\residual{\matlr_s}{H\newprod \matlr_s}}^2_{\fro} \Big]\ \dd s.
 \end{align}
 
{\noindent {\bf Step 1: a simplified form for low-rank dynamics.}} 
More specifically, we prove that under the one-sided assumption of $L_j$, the low-rank dynamics takes the following form in Ito's SDE formalism: 
\begin{align}
\label{eq::simplified_lr}
    \dd {\matlr} =A^I({\matlr})\dd t + i  \residual{{\matlr} }{H\newprod {\matlr} } \dd t +\sum_j G_{j,\theta}({\matlr} )\, \dd W_j.
\end{align}

We consider the projected SDE \eqref{eqn:projsde} back into Ito's form and we define 
\begin{align}
\label{eq:opC}
\opC{\matlr}{G} := \RGD{G}{\matlr}{G},
\end{align}
so that we can concisely write
\begin{align}
\label{eq:projIto}
    \dd \matlr = \Pi_{\matlr} A^I(\matlr) - \frac{1}{2}\sum_{j} \big(\Pi_{\matlr} \opC{\matlr}{G_{j,\theta}} 
    - \opC{\matlr}{\Pi_{\matlr} G_{j,\theta}}\big)\dd t
    +\sum\Pi_{\matlr} G_{j,\theta}\, \dd W_j .
\end{align}
The key observation is that if $L_j$ only acts locally on one sub-system, then 
\begin{align}
\label{eq:vanish_res}
\residual{\matlr}{L_j\newprod \matlr} =  0.
\end{align}
Suppose $L_j$ only acts the first sub-system, and $\matlr = U S V^\transpose$, then it is not hard to show that $L_j \newprod \matlr = L U S V^\transpose$, so that $\residual{\matlr}{L_j\newprod \matlr} = P_U^\perp \big(L_j \newprod \matlr\big) P_{\bar V}^{\perp} = 0$. Similar results holds if $L_j$ only acts on the second sub-system.

This directly implies that $\residual{\matlr}{G_{j,\theta}} = 0$, and as a consequence, 
\begin{align*}
\Pi_{\matlr} G_{j,\theta} \myeq{\eqref{eq::res}}&\ G_{j,\theta} - \residual{\matlr}{G_{j,\theta}} - \Re \Tr\big(\matlr^\dagger G_{j,\theta}\big) \matlr \\
=&\  G_{j,\theta}  - \Re\big\{\inner{\psilr}{ (L_j - \ell_j(\psilr)) \psilr}\big\} \matlr \qquad (\text{with}\ \ell_j(\psilr) = \inner{\psilr}{L_j \psilr})\\
=&\ G_{j,\theta}.
\end{align*}
By this equality, the above dynamics \eqref{eq:projIto} can be simplified to 
\begin{align}
\label{eq::lr_v1}
    \dd \matlr = \Pi_{\matlr} A^I(\matlr) - \frac{1}{2}\sum_{j} \big(\Pi_{\matlr} \opC{\matlr}{G_{j,\theta}} 
    - \opC{\matlr}{G_{j,\theta}}\big)\dd t
    +\sum G_{j,\theta}\, \dd W_j .
\end{align}

Next, we continue to simplify terms. First consider
\begin{align}
\label{eq:pi_opc}
\begin{aligned}
&\ \Pi_{\matlr} \opC{\matlr}{G_{j,\theta}} \\
\myeq{\eqref{eq::res}}&\ \opC{\matlr}{G_{j,\theta}} - \residual{{\matlr} }{ \opC{\matlr}{G_{j,\theta}}} - \Re\Tr(\matlr^\dagger \opC{\matlr}{G_{j,\theta}}) \matlr  \\
\myeq{\eqref{eqn::matG}}&\ \opC{\matlr}{G_{j,\theta}} -\residual{{\matlr} } {i \RGD{\theta_j}{\matlr}{G_{j,\theta}} G_{j,\theta} + e^{2 i \theta_j} (L_j - \ell_j)^2 \newprod \matlr} \\
&\qquad - \residual{\matlr} { e^{2i\theta_j}\Big( -\Tr\big(\matlr^\dagger (L_j - \ell_j)^2 \newprod \matlr \big) \matlr \Big)  - \norm{ G_j}_\fro^2\ \matlr} \\
&\qquad- \Re\Tr\Bigg(\matlr^\dagger \bigg(\begin{aligned} 
& i \RGD{\theta_j}{\matlr}{G_{j,\theta}} G_{j,\theta} + e^{2 i \theta_j } (L_j - \ell_j)^2 \newprod \matlr \\
&\qquad + e^{2i\theta_j}\Big( -\Tr\big(\matlr^\dagger (L_j - \ell_j)^2 \newprod \matlr \big) \matlr \Big)  - \norm{ G_j}_\fro^2\ \matlr \bigg)\end{aligned} \Bigg) \matlr \\
=&\ \opC{\matlr}{G_{j,\theta}}-\Re\Tr\bigg(e^{2 i \theta_j} \matlr^\dagger  (L_j - \ell_j)^2 \newprod \matlr  - e^{2 i \theta_j} \Tr\big(\matlr^\dagger  (L_j - \ell_j)^2 \newprod \matlr \big) -\norm{ G_j}_\fro^2  \bigg)\matlr\\
=&\ \opC{\matlr}{G_{j,\theta}} + \norm{G_j }_\fro^2 {\matlr},
\end{aligned}
\end{align}
where we similarly used the assumption that $L_j$ acts on only one-subsystem to make simplifications so that the above residual terms $\residual{\cdot}{\cdot}$ will all vanish; besides, we also use the fact that $\Tr(\matlr^\dagger G_{ j , \theta})=0$.
Then we continue to look at 
\begin{align}
\label{eq::pi_AI}
\begin{aligned}
   \Pi_{\matlr}  A^I &=A^I-\residual{{\matlr} }{A^I} - \big(\retr{{\matlr} ^\dagger A^I}\big) {\matlr}  \\
&= A^I-\residual{\matlr}{\big(-iH-\frac{1}{2}\sum_{j} (L_j^\dagger L_j-2\ell_j^* L_j+\abs{\ell_j}^2)\big)\newprod \matlr}\\
&\quad - \Big(\retr{{\matlr} ^\dagger \big(-iH-\frac{1}{2}\sum_{j} (L_j^\dagger L_j-2\ell_j^* L_j+\abs{\ell_j}^2)\big)\newprod \matlr}\Big) {\matlr}  \\
&= A^I+i \residual{{\matlr} }{H\newprod {\matlr} }+\frac{1}{2}\sum_{j} \Re\Tr{(L_j \newprod \matlr)^\dagger(L_j\newprod \matlr)-2\ell_j^* \ell_j+\abs{\ell_j}^2}\matlr\\   
   &= A^I +i \residual{{\matlr} }{H\newprod {\matlr} }+\frac{1}{2} \sum \norm{ G_j }_\fro^2 \matlr,
   \end{aligned}
\end{align}
where we use the fact that $L_j^\dagger L_j$ is also one sided, and $\Re\Tr{\matlr^\dagger \big(iH\newprod \matlr\big)}=0$ as $H$ is Hermitian. Besides, we also used the equality that 
\begin{align}
\label{eqn:Gnorm}
\begin{aligned}
\norm{G_j}_\fro^2 &= \Tr{(L_j \newprod\matlr-\ell_j\matlr)^\dagger(L_j \newprod\matlr-\ell_j\matlr)} \\
&= \Tr{(L_j \newprod\matlr)^\dagger (L_j \newprod\matlr) - \ell_j^* \matlr^\dagger \big(L_j \newprod\matlr\big) -\ell_j (L_j \newprod\matlr)^\dagger \matlr + \ell_j^2} \\
&=\Tr{(L_j \newprod\matlr)^\dagger (L_j \newprod\matlr)-\abs{\ell_j}^2 }.
\end{aligned}
\end{align}
Finally, by combining \eqref{eq:pi_opc}  and \eqref{eq::pi_AI} into \eqref{eq::lr_v1} and with some simplifications, we can obtain \eqref{eq::simplified_lr}.

 \medskip 
{\noindent {\bf Step 2: we prove the error estimate in \eqref{eq:err_lr}.}} \medskip 

We first collect some facts:
\begin{lemma}
\label{lem:opbound}
For any $\matlr,\matqsd$, with $\norm{\matlr}_\fro= \norm{\matqsd}_\fro =1$, one has 
\begin{align*}
\begin{aligned}
    & \norm{G_j(\matlr)-G_j(\matqsd)}_\fro\leq 4\ \norm{L_j }_{\infty}\ \norm{\matlr-\matqsd}_\fro ,\\ 
    & \Re\ \langle \matlr-\matqsd ,A^I(\matlr)-A^I(\matqsd) \rangle_\fro \leq \big(5 \sum_{j=1}^d \norm{L_j}_\fro^2\big)\ \norm{\matlr - \matqsd }_\fro^2.
\end{aligned}
\end{align*}
\end{lemma}
The detailed proof is postponed to the next step.
Let us denote the difference as $E_t := {\matlr}_t - \matqsd_t$, then clearly,
\begin{align*}
    \dd E_t = A^I({\matlr}_t)-A^I(\matqsd_t)+i \residual{{\matlr}_t}{H\newprod {\matlr}_t} \dd t+ \sum_{j}  G_{j,\theta}({\matlr}_t)-G_{j,\theta}({\matqsd}_t) \dd W_t.
\end{align*}
By It\^o's formula and Lemma~\ref{lem:opbound},
\begin{align*}
    \frac{\dd}{\dd t}\ \mathbb{E} \norm{E_t}_\fro^2 &=2 \mathbb{E}\Big[\Re\langle E_t, A^I({\matlr}_t)-A^I(\matqsd_t)\rangle_\fro\Big]\ + 2 \mathbb{E}\Big[\Re\langle E_t,i \residual{\matlr_t}{H\newprod \matlr_t} \rangle_\fro\Big] \\
&\qquad+\sum_{j} \mathbb{E} \Big[\norm{e^{i\theta_j}\big(G_{j}(\matlr_t) - G_{j}(\matqsd_t)\big) }^2_\fro\Big] \\
&\leq \big(10\ \sum_{j} \norm{L_j }_\fro^2\big) \mathbb{E}\big[\norm{E_t }_\fro^2\big] \\
&\qquad + \mathbb{E}\big[\norm{  \residual{\matlr_t}{H\newprod \matlr_t}}_\fro^2\big] + \mathbb{E}\big[\norm{E_t}_\fro^2\big] \qquad \text{(by Young's inequality)}\\
&\qquad + \big(16 \sum_{j} \norm{L_j }_\fro^2\big) \mathbb{E}\big[\norm{E_t }^2_\fro\big] \\
&= \mathbb{E} \big[\norm{  \residual{\matlr_t}{H\newprod \matlr_t}}_\fro^2\big] + \big(1 + 26 \sum_j\norm{L_j}_\fro^2\big)\ \mathbb{E}\big[\norm{E_t }_\fro^2\big].
\end{align*}
Then the final conclusion easily follows from the Grownwall's inequality.

\medskip 
{\noindent {\bf Step 3: Proof of Lemma~\ref{lem:opbound}.}} \smallskip 

Recall the expression $G_j(\matqsd) = \big(L_j - \ell_j(\matqsd)\big) \newprod \matqsd$ where $\ell_j(\matqsd) \equiv \ell_j(\psiqsd) \equiv \inner{\matqsd}{L_j \newprod \matqsd}_{\fro} \equiv \inner{\psiqsd}{L_j \psiqsd}$ and $\matqsd = \mat(\psiqsd)$. Since we assumed that the states are normalized, we know that 
\begin{align}
\label{eqn::ell_bound}
\abs{\ell_j(\matqsd)} \le \norm{L_j}_{\infty} \norm{\psiqsd}^2 = \norm{L_j}_{\infty}.
\end{align}
By the triangle inequality, 
it is not hard to obtain that
\begin{align}
\label{eqn::ell_diff}
\begin{aligned}
    \abs{\ell_j(\matqsd)-\ell_j(\matlr)} &= \abs{\inner{\psiqsd}{L_j \psiqsd} - \inner{\psilr}{L_j \psilr}} \\
    &\leq \abs{\inner{\psiqsd}{L_j (\psiqsd - \psilr)}} + \abs{\inner{\psiqsd - \psilr}{L_j \psilr}} \\
    &\leq 2 \norm{ L_j}_{\infty} \norm{\psilr - \psiqsd} \\
    & \equiv 2 \norm{ L_j}_{\infty} \norm{\matqsd - \matlr}_{\fro},
\end{aligned}
\end{align}
and also 
\begin{align*}
\norm{G_j(\matqsd) - G_j(\matlr)}_{\fro} &\le \norm{L_j \newprod (\matqsd - \matlr)}_{\fro} + \abs{\ell(\matqsd) - \ell(\matlr)} \cdot \norm{\matqsd}_{\fro} + \abs{\ell_j(\matlr)} \cdot \norm{\matqsd - \matlr}_{\fro} \\
&\qquad = \big(4 \norm{L_j}_{\infty}\big) \norm{\matqsd - \matlr}_{\fro}.
\end{align*}

Next let us estimate the following by returning to the wave function form:
\begin{align*}
&\ \Re\ \langle \matlr-\matqsd ,A^I(\matlr)-A^I(\matqsd) \rangle_\fro = \Re\ \langle \psilr-\psiqsd, a^I (\psilr) - a^I(\psiqsd) \rangle \\
=&\ \Re \sum_{j=1}^d -\frac{1}{2} \inner{ \psilr-\psiqsd}{L_j^\dagger L_j (\psilr-\psiqsd)} \\
&\qquad + \Re \sum_{j=1}^d \inner{ \psilr-\psiqsd}{\ell_j^*(\psiqsd) L_j \psiqsd - \ell_j^*(\psilr) L_j \psilr} - \frac{1}{2} \inner{\psilr - \psiqsd}{\abs{\ell_j(\psilr)}^2 \psilr - \abs{\ell_j(\psiqsd)}^2 \psiqsd} \\
\le&\  \Re \sum_{j=1}^d \inner{ \psilr-\psiqsd}{\ell_j^*(\psiqsd) L_j \psiqsd - \ell_j^*(\psilr) L_j \psilr} - \frac{1}{2} \inner{\psilr - \psiqsd}{\abs{\ell_j(\psilr)}^2 \psilr - \abs{\ell_j(\psiqsd)}^2 \psiqsd} \\
=&\ \Re \sum_{j=1}^d \inner{ \psilr-\psiqsd}{\ell_j^*(\psiqsd) L_j (\psiqsd -\psilr)} + \inner{\psilr - \psiqsd}{\ell_j^*(\psiqsd) L_j \psilr - \ell_j^*(\psilr) L_j \psilr} \\
&\qquad + \Re\sum_{j=1}^d - \frac{1}{2} \inner{\psilr - \psiqsd}{\abs{\ell_j(\psilr)}^2 \psilr} +\frac{1}{2} \inner{\psilr-\psiqsd}{\abs{\ell_j(\psiqsd)}^2 \psiqsd},
\end{align*}
where the Hamiltonian term simply vanishes in the second line, and in the third line we use the fact that $L_j^\dagger L_j$ is positive-semidefinite. 
Then we need to estimate the above three components one by one. For the first term
\begin{align*}
& \Re \sum_{j=1}^d \inner{ \psilr-\psiqsd}{\ell_j^*(\psiqsd) L_j (\psiqsd -\psilr)} \le \abs{\ell_j(\psiqsd)} \cdot \norm{L_j}_{\infty} \cdot \norm{\psilr - \psiqsd}^2 \myle{\eqref{eqn::ell_bound}}\ \norm{L_j}_{\infty}^2 \cdot  \norm{\psiqsd - \psilr}^2,
\end{align*}
and for the second term,
\begin{align*}
& \Re\ \inner{\psilr - \psiqsd}{\ell_j^*(\psiqsd) L_j \psilr - \ell_j^*(\psilr) L_j \psilr} \\
&\le \abs{\ell_j(\psiqsd)} \cdot \norm{L_j}_{\infty} \cdot \norm{\psiqsd-\psilr} + \abs{\ell_j(\psilr)} \cdot \norm{L_j}_{\infty} \cdot  \norm{\psiqsd-\psilr} \myle{\eqref{eqn::ell_bound}} 2 \norm{L_j}_{\infty}^2 \cdot \norm{\psiqsd - \psilr}.
\end{align*}
Then we need to estimate
\begin{align*}
& \Re\ \Big\{ - \frac{1}{2} \inner{\psilr - \psiqsd}{\abs{\ell_j(\psilr)}^2 \psilr} +\frac{1}{2} \inner{\psilr-\psiqsd}{\abs{\ell_j(\psiqsd)}^2 \psiqsd} \Big\}\\
=&\Re\Big\{ - \frac{1}{2} \inner{\psilr - \psiqsd}{(\abs{\ell_j(\psilr)}^2 - \abs{\ell_j(\psiqsd)}^2)\psilr} +\frac{1}{2} \inner{\psilr-\psiqsd}{\abs{\ell_j(\psiqsd)}^2 (\psiqsd - \psilr)} \Big\}\\
\le &\ \frac{1}{2} \abs\Big{\ \abs{\ell_j(\psilr)}^2 - \abs{\ell_j(\psiqsd)}^2} \cdot \norm{\psilr - \psiqsd} + 0 \\
= &\ \frac{1}{2} \abs\Big{\ \big(\abs{\ell_j(\psilr)} + \abs{\ell_j(\psiqsd)}\big) \cdot \big(\abs{\ell_j(\psilr)} - \abs{\ell_j(\psiqsd)}\big)\ }\ \cdot \norm{\psilr - \psiqsd} \\
\myle{\eqref{eqn::ell_bound}} &\ \norm{L_j}_{\infty} \cdot \abs{\ell_j(\psilr) - \ell_j(\psiqsd)} \cdot \norm{\psiqsd - \psilr} \\
\myle{\eqref{eqn::ell_diff}} &\ 2\ \norm{L_j}_{\infty}^2\ \norm{\psiqsd - \psilr}^2.
\end{align*}
Finally, by summarizing the above, we have
\begin{align*}
\Re\ \langle \matlr-\matqsd ,A^I(\matlr)-A^I(\matqsd) \rangle_\fro &\le \big(5 \sum_{j=1}^d \norm{L_j}_{\infty}^2\big)\ \norm{\psilr - \psiqsd}^2 = \big(5 \sum_{j=1}^d \norm{L_j}_{\infty}^2\big)\ \norm{\matlr - \matqsd}^2_{\fro}.
\end{align*}

\section{Proofs for Section \ref{sec:3}}

\subsection{Proof of \lemref{lemma:dm}}
  \label{prf:dm}
 
For the It\^o SDE \eqref{eqn:homo_qsd}, it is straightforward to obtain that
\begin{align}
\label{eq:dotdm}
    \dot{\rho} = \mathbb{E}\big[a^I(\psiqsd) \psiqsd^\dagger + \psiqsd \big(a^{I}(\psiqsd)\big)^\dagger + \sum_{j}  g_{j,\theta}(\psiqsd) g_{j,\theta}^\dagger(\psiqsd) \big].
\end{align}

Let us recall the low-rank dynamics in Ito's form from \eqref{eq:projIto}, also re-stated below for convenience: 
\begin{align}
\label{eq:dtmatlr}
    \dd \matlr = \underbrace{\Big(\Pi_{\matlr} A^I(\matlr) - \frac{1}{2}\sum_{j} \big(\Pi_{\matlr} \opC{\matlr}{G_{j,\theta}} 
    - \opC{\matlr}{\Pi_{\matlr} G_{j,\theta}}\big)\dd t \Big)}_{=: \matA(\matlr)}
    +\sum \Pi_{\matlr} G_{j,\theta}\, \dd W_j,
\end{align}
where we call that $\opC{\matlr}{G} := \RGD{G}{\matlr}{G}$ from \eqref{eq:opC}.
Therefore, 
\begin{align*}
 \dot{\varrho} = \mathbb{E}\big[ \vect(\matA(\matlr)) \psilr^\dagger + \psilr \big(\vect(\matA(\matlr))\big)^\dagger + \sum_{j}  \vect\big(\Pi_{\matlr} G_{j,\theta}\big) \vect\big(\Pi_{\matlr} G_{j,\theta}\big)^\dagger \big], \qquad \psilr = \vect(\matlr).
\end{align*}

In the following, we need to simplify the above terms, and finally, at $\psilr_0 = \psiqsd_0$,we obtain:
\begin{align}
\label{eqn:Ddotq}
 \dot{\varrho}_0 - \dot{\rho}_0 = - \sum_{j=1}^d\ (e^{2i\theta_j}q_j\psilr_0^\dagger +e^{-2i\theta_j}\psilr_0 q_j^\dagger) +C_r,    
\end{align}
where 
\begin{align}
\label{eqn::Cr_r0_qj}
\begin{aligned}
    C_r &= -r_0 \psilr_0^\dagger - \psilr_0 r_0^\dagger+\sum_{j=1}^d \vect\big(\Pi_{\matlr} G_{j,\theta}\big) \vect\big(\Pi_{\matlr} G_{j,\theta}\big)^\dagger-g_{j,\theta}(\psilr_0) g_{j,\theta}^\dagger(\psilr_0),\\
    \mat(r_0) &= \residual{\matlr_0}{-iH\newprod \matlr_0} - \frac{1}{2} \sum_{j=1}^d \Big( 
    \residual{\matlr_0}{L_j^\dagger L_j\newprod \matlr_0} - 2\ell_j^*\residual{\matlr_0}{G_j}+ \norm{\residual{\matlr_0}{G_j}}_\fro^2 \matlr_0\Big) \\
    &\qquad -\frac{1}{2} \sum_{j=1}^d \big( U\delta U_j^\dagger G_j P_{\bar{V}}^\perp+P_U^\perp G_j \delta \bar{V}_jV^\transpose \big), \\
    \mat(q_j) &= \frac{1}{2} \Big\{ (L_j-\ell_j)\newprod \residual{\matlr_0}{G_j}-\residual{\matlr_0}{(L_j-\ell_j)\newprod \residual{\matlr_0}{G_{j}}} \\
    &\qquad\qquad -\Tr\big(\matlr_0^\dagger (L_j-\ell_j)\newprod \residual{\matlr_0}{G_j}\big)\matlr_0 -\delta U_jU^\dagger G_j P_{\bar{V}}^\perp-P_U^\perp G_j \bar{V}\delta V_j^\transpose\Big\}.
    \end{aligned}
\end{align}
In the above, we give the expression of the matrix forms of $r_0$ and $q_j$, which uniquely determine these two vectors for the bipartite system. \medskip

{\noindent {\bf Step 1: Simplifications of $\vect\big(\Pi_{\matlr} G_{j,\theta}\big)$ in \eqref{eq:dtmatlr}.}} \medskip 

It is not hard to verify that
\begin{align*}
    \Pi_{\matlr}G_{j,\theta} \myeq{\eqref{eq::res}}&\ G_{j,\theta} - \residual{\matlr}{G_{j,\theta}} = e^{i\theta_j}\Pi_{\matlr}G_j,
\end{align*}
as the operator $\residual{\matlr}{\cdot}$ is complex linear, the norm-preservation term simplify vanishes above due to the expression of $G_{j,\theta}$ (which we have similarly verified in Appendix~\ref{app::sde_lowrank} for \propref{thm::local_sde}).

\bigskip

{\noindent {\bf Step 2: Simplifications of $\Pi_{\matlr} \opC{\matlr}{G_{j,\theta}}$ inside $\vect(\matA(\matlr))$ in \eqref{eq:dtmatlr}.}} \medskip

Under the assumption of fixed $\theta_j$ locally, the derivative of $\theta_j$ vanishes; more specifically, $\RGD{\theta_j}{\cdot}{\cdot} = 0$ in Lemma \ref{lem:Dgg}, so that
\begin{align*}
    \opC{\matlr}{G_{j,\theta}} \myeq{\eqref{eq:opC}}&\ \RGD{G_{j,\theta}}{\matlr}{G_{j,\theta}} \\
    \myeq{\eqref{eqn::matG}} &\ e^{2i\theta_j}(L_j-\ell_j)^2\newprod \matlr+ e^{2i\theta_j}\Big(-\Tr{\big(\matlr^\dagger (L_j-\ell_j)^2\newprod \matlr\big)\matlr} \Big) -\norm{ G_j}_\fro^2 \matlr.
\end{align*}

Recall that the low-rank dynamics is norm-preserved $\Tr{\matlr^\dagger \matlr}=1$, and clearly $\residual{\matlr}{\matlr}=0$. We can make simplifications assisted with the last equation,
\begin{align}
\label{eqn::pi_opC}
\begin{aligned}
    &\ \Pi_{\matlr} \opC{\matlr}{G_{j,\theta}} \\
    \myeq{\eqref{eq::res}}&\ \opC{\matlr}{G_{j,\theta}} - \residual{\matlr}{\opC{\matlr}{G_{j,\theta}}} - \Re\Big\{\Tr\big(\matlr^\dagger \opC{\matlr}{G_{j,\theta}}\big)\Big\}\matlr \\
    =&\ \opC{\matlr}{G_{j,\theta}}- \residual{\matlr}{e^{2i\theta_j}(L_j-\ell_j)^2\newprod \matlr- e^{2i\theta_j}\Tr{\big(\matlr^\dagger (L_j-\ell_j)^2\newprod \matlr\big)\matlr}  -\norm{ G_j}_\fro^2 \matlr} \\
    &\quad - \Re\bigg\{\Tr\bigg(\matlr^\dagger\Big( e^{2i\theta_j}(L_j-\ell_j)^2\newprod \matlr- e^{2i\theta_j}\Tr{\big(\matlr^\dagger (L_j-\ell_j)^2\newprod \matlr\big)\matlr}  -\norm{ G_j}_\fro^2 \matlr\big)\Big)\bigg)\bigg\}\matlr \\ 
    =&\ \opC{\matlr}{G_{j,\theta}} -\residual{\matlr}{e^{2i\theta_j}(L_j-\ell_j)^2\newprod \matlr} + \norm{G_j}_\fro^2\matlr \\
    =&\ e^{2i\theta_j}\Big((L_j-\ell_j)^2\newprod \matlr-\residual{\matlr}{(L_j-\ell_j)^2\newprod \matlr}-\Tr{\big(\matlr^\dagger (L_j-\ell_j)^2\newprod \matlr\big)}\matlr\Big).
   \end{aligned}
\end{align}

{\noindent {\bf Step 3: Simplifications of $\opC{\matlr}{\Pi_{\matlr} G_{j,\theta}}$ inside $\vect(\matA(\matlr))$ in \eqref{eq:dtmatlr}.}} \medskip

We can directly estimate that
\begin{align*}
    &\ \opC{\matlr}{\Pi_{\matlr} G_{j,\theta}} \\
    \myeq{\eqref{eq:opC}}&\ e^{i\theta_j}\RGD{\Pi_{\matlr} G_j}{\matlr}{\Pi_{\matlr} G_{j,\theta}} \\
    \myeq{\eqref{eq::res}}&\ e^{i\theta_j} \RGD{(G_j-\residual{\matlr}{G_j})}{\matlr}{\Pi_{\matlr} G_{j,\theta}}\\
    =&\ e^{i\theta_j}\Big(\RGD{G_j}{\matlr}{\Pi_{\matlr} G_{j,\theta}}-\RGD{\residual{\matlr}{G_j}}{\matlr}{\Pi_{\matlr} G_{j,\theta}}\Big)\\
    =&\ e^{i\theta_j}\Big(\RGD{G_j}{\matlr}{\Pi_{\matlr} G_{j,\theta}} - \lim_{\epsilon\to0} \frac{\dd}{\dd \epsilon}\Big\rvert_{\epsilon=0}\ \residual{\matlr+\epsilon \Pi_{\matlr}(G_{j,\theta})}{G_{j}} -\residual{\matlr}{\RGD{G_j}{\matlr}{\Pi_{\matlr} G_{j,\theta}}}\Big).
\end{align*}
In the last line, we used the product formula and note that $G_j \equiv G_j(\matlr)$ implicitly depends on $\matlr$ here. By the definition in Proposition \ref{Thm:project},
$
\matlr+\epsilon \Pi_{\matlr}(G_{j,\theta})
$
can be viewed as a dynamical low-rank for $\dd \matlr =\Pi_{\matlr}(G_{j,\theta})(\matlr) \dd t = e^{i \theta_j} \Pi_{\matlr} G_j(\matlr)\ \dd t$ for a small time period $\epsilon$. Therefore,
\begin{align}
\label{eqn:DPHIR}
\begin{aligned}
&\ \lim_{\epsilon\to0} \frac{\dd}{\dd \epsilon}\Big\rvert_{\epsilon=0}\ \residual{\matlr+\epsilon \Pi_{\matlr}(G_{j,\theta})}{G_j}  \\
=&\ \lim_{\epsilon\to0}\ \frac{P_{U(\epsilon)}^\perp G_j P_{\bar V(\epsilon)}^\perp - P_{U}^\perp G_j P_{\bar V}^\perp}{\epsilon} \\
=&\ \big( - e^{i \theta_j} \delta U_j U^\dagger - e^{-i \theta_j} U (\delta U_j)^\dagger \big) G_{j} P_{\bar{V}}^\perp + P_{U}^\perp G_j \big( - e^{-i\theta_j} \delta \bar{V}_j {V}^\transpose - \bar{V} e^{i\theta_j} (\delta V_j)^\transpose \big) \\
=&\ -e^{i\theta_j}\underbrace{(\delta U_jU^\dagger G_j P_{\bar{V}}^\perp+P_U^\perp G_j \bar{V}\delta V_j^\transpose)}_{:= \eta_j}  - e^{-i\theta_j}\underbrace{(U\delta U_j^\dagger G_j P_{\bar{V}}^\perp+P_U^\perp G_j \delta \bar{V}_jV^\transpose)}_{:= \xi_j}.
\end{aligned}
\end{align}
By the last equation and Lemma~\ref{lem:Dgg}, we can obtain
\begin{align}
\label{eq::opC_Pi_G}
\begin{aligned}
    &\ \opC{\matlr}{\Pi_{\matlr} G_{j,\theta}} \\
  =&\ e^{i\theta_j}\Big(\RGD{G_j}{\matlr}{\Pi_{\matlr} G_{j,\theta}} - \lim_{\epsilon\to0} \frac{\dd}{\dd \epsilon}\Big\rvert_{\epsilon=0}\ \residual{\matlr+\epsilon \Pi_{\matlr}(G_{j,\theta})}{G_{j}} -\residual{\matlr}{\RGD{G_j}{\matlr}{\Pi_{\matlr} G_{j,\theta}}}\Big) \\
    \myeq{\eqref{eqn:RGD_G}}&\ e^{i\theta_j}\Big( e^{i\theta_j}(L_j -\ell_j)\newprod \Pi_{\matlr} G_j  -e^{i\theta_j}\Tr(\matlr^\dagger L_j \newprod \Pi_{\matlr} G_j) \matlr-  e^{-i\theta_j}\Tr \big((\Pi_{\matlr} G_j)^\dagger L_j\newprod \matlr\big) \matlr \\
    &\qquad  +e^{i\theta_j}\eta_j+ e^{-i\theta_j}\xi_j  \\
    &\qquad  -e^{i\theta_j}\residual{\matlr}{(L_j -\ell_j)\newprod \Pi_{\matlr} G_j}\Big)\\
    =&\ e^{2i\theta_j}\Big((L_j -\ell_j)\newprod \Pi_{\matlr} G_j - \Tr\big(\matlr^\dagger (L_j-\ell_j) \newprod \Pi_{\matlr} G_j\big) \matlr - \residual{\matlr}{(L_j -\ell_j)\newprod \Pi_{\matlr} G_j} +\eta_j\Big)\\
    \quad & +( \xi_j - \norm{\Pi_{\matlr}G_j}_\fro^2\matlr).
   \end{aligned}
\end{align}
In the above, we used the fact that $\Tr \big((\Pi_{\matlr} G_j)^\dagger L_j\newprod \matlr\big) = \norm{\Pi_{\matlr}G_j}_\fro^2$. To verify this, it is straightforward to validate that $\Tr(\matlr^\dagger \Pi_{\matlr}G_j)=0$, and thus 
\begin{align*}
    \Tr \big((\Pi_{\matlr} G_j)^\dagger L_j\newprod \matlr\big) &=\Tr \big((\Pi_{\matlr} G_j)^\dagger (L_j-\ell_j)\newprod \matlr\big) \\
    &=\Tr((\Pi_{\matlr} G_j)^\dagger G_j)= \Tr((\Pi_{\matlr} G_j)^\dagger \Pi_{\matlr}G_j) = \norm{\Pi_{\matlr}G_j}_\fro^2.
\end{align*}

Then we can simplify the term $\Pi_{\matlr} A^I(\matlr)$ in a similar way to \eqref{eq::pi_AI} as follows:
\begin{align}
\label{eqn::AI_proj}
\begin{aligned}
   (\unit - \Pi_{\matlr})  A^I 
   \myeq{\eqref{eq::res}}&\ \residual{{\matlr} }{A^I} + \big(\retr{{\matlr} ^\dagger A^I}\big) {\matlr}  \\
=&\ \residual{\matlr}{\big(-iH-\frac{1}{2}\sum_{j} (L_j^\dagger L_j-2\ell_j^* L_j+\abs{\ell_j}^2)\big)\newprod \matlr}\\
&\quad + \Big(\retr{{\matlr} ^\dagger \big(-iH-\frac{1}{2}\sum_{j} (L_j^\dagger L_j-2\ell_j^* L_j+\abs{\ell_j}^2)\big)\newprod \matlr}\Big) {\matlr}  \\
=&\ -i \residual{{\matlr} }{H\newprod {\matlr} }-\frac{1}{2} \residual{\matlr}{\sum_{j} (L_j^\dagger L_j-2\ell_j^* L_j) \newprod \matlr} \\
&\qquad -\frac{1}{2}\sum_{j} \Re\Tr{(L_j \newprod \matlr)^\dagger(L_j\newprod \matlr)-2\ell_j^* \ell_j+\abs{\ell_j}^2}\matlr\\   
  \myeq{\eqref{eqn:Gnorm}} &\ - i \residual{{\matlr} }{H\newprod {\matlr} } - \frac{1}{2} \residual{\matlr}{\sum_{j} (L_j^\dagger L_j-2\ell_j^* L_j) \newprod \matlr} - \frac{1}{2} \sum_{j} \norm{ G_j }_\fro^2 \matlr \\
  =&\ - i \residual{{\matlr} }{H\newprod {\matlr} }-\frac{1}{2} \sum_{j} \Big(\residual{\matlr}{(L_j^\dagger L_j)\newprod \matlr} - 2\ell_j^* \residual{\matlr}{L_j\newprod \matlr} + \norm{ G_j }_\fro^2 \matlr\Big) \\
  =&\ - i \residual{{\matlr} }{H\newprod {\matlr} } - \frac{1}{2} \sum_{j} \Big(\residual{\matlr}{(L_j^\dagger L_j)\newprod \matlr} - 2\ell_j^* \residual{\matlr}{G_j} + \norm{ G_j }_\fro^2 \matlr\Big).
  \end{aligned}
\end{align}

{\noindent {\bf Step 4: Proof of \eqref{eq:dtmatlr} for the general case.}} \medskip

Now we will combine all the above estimates together evaluated at the same initial condition $\matlr_0=\matqsd_0$:
\begin{align*}
 &\ A^I(\matqsd_0)-\matA(\matlr_0)\\
 \myeq{\eqref{eq:dtmatlr}}&\ (I-\Pi_{\matlr_0}) A^I(\matlr_0) + \frac{1}{2}\sum_{j} \Pi_{\matlr_0}\opC{\matlr_0}{G_{j,\theta}}-\opC{\matlr_0}{\Pi_{\matlr_0}G_{j,\theta}} \\
 \myeq{\eqref{eqn::AI_proj},\eqref{eqn::pi_opC},\eqref{eq::opC_Pi_G}}&\ \residual{\matlr_0}{-iH\newprod \matlr_0}-\frac{1}{2}\sum_{j} \big(\residual{\matlr_0}{L_j^\dagger L_j\newprod \matlr_0} - 2\ell_j^*\residual{\matlr_0}{G_j}+ \norm{G_j}_\fro^2 \matlr_0\big)  \\
 &+ \frac{1}{2} \sum_{j} e^{2i\theta_j}\Big((L_j-\ell_j)^2\newprod \matlr_0-\residual{\matlr_0}{(L_j-\ell_j)^2\newprod \matlr_0}-\Tr{\big(\matlr_0^\dagger (L_j-\ell_j)^2\newprod \matlr_0\big)}\matlr_0\Big)\\
 &-\frac{1}{2} \sum_{j} e^{2i\theta_j}\Big((L_j -\ell_j)\newprod \Pi_{\matlr_0} G_j - \Tr\big(\matlr_0^\dagger (L_j-\ell_j) \newprod \Pi_{\matlr_0} G_j\big) \matlr_0\Big) \\
 &- \frac{1}{2}\sum_{j} e^{2i \theta_j} \Big(- \residual{\matlr_0}{(L_j -\ell_j)\newprod \Pi_{\matlr_0} G_j} +\eta_j\Big) \\
 &- \frac{1}{2}\sum_{j} \big( \xi_j - \norm{\Pi_{\matlr_0}G_j}_\fro^2\matlr_0\big) \\
 =&\ \underbrace{\residual{\matlr_0}{-iH\newprod \matlr_0}-\frac{1}{2}\sum_{j} \big(\residual{\matlr_0}{L_j^\dagger L_j\newprod \matlr_0} - 2\ell_j^*\residual{\matlr_0}{G_j}+ \norm{\residual{\matlr_0}{G_j}}_\fro^2 \matlr_0+\xi_j\big)}_{:=\ R_0} \\
 & + \sum_{j} e^{2i\theta_j} \underbrace{ \frac{1}{2} \left( \begin{aligned} & (L_j-\ell_j)\newprod \residual{\matlr_0}{G_j}-\residual{\matlr_0}{(L_j-\ell_j)\newprod \residual{\matlr_0}{G_{j}}} \\
 &\qquad -\Tr\big(\matlr_0^\dagger (L_j-\ell_j)\newprod \residual{\matlr_0}{G_j}\big)\matlr_0-\eta_j \end{aligned}\right)}_{:=\ Q_j},
\end{align*}
where we use the fact that $\norm{G_j}_\fro^2= \norm{\Pi_{\matlr}G_j}_\fro^2+ \norm{\residual{\matlr}{G_j}}_\fro^2$. Denote $r_0=\vect(R_0)$ and $q_j = \vect(Q_j)$, then we can straightforwardly verify \eqref{eqn:Ddotq}:
\begin{align*}
 \dot{\varrho}(0)-\dot{\rho}(0) &=    -\vect(A^I(\matlr_0)-\matA(\matlr_0)) \psilr_0^\dagger - \psilr_0 \big(\vect( A^I(\matlr_0)-\matA(\matlr_0))\big)^\dagger \\
 &\quad +\sum_{j}  \vect\big(\Pi_{\matlr} G_{j,\theta}\big) \vect\big(\Pi_{\matlr} G_{j,\theta}\big)^\dagger-g_{j,\theta}(\psilr_0) g_{j,\theta}^\dagger(\psilr_0) \\
 &=-(r_0+\sum e^{2i\theta_j}q_j)\psilr_0^\dagger -\psilr_0(r_0+\sum e^{2i\theta_j}q_j)^\dagger \\
 &\quad +\sum_{j}  \vect\big(\Pi_{\matlr} G_{j,\theta}\big) \vect\big(\Pi_{\matlr} G_{j,\theta}\big)^\dagger-g_{j,\theta}(\psilr_0) g_{j,\theta}^\dagger(\psilr_0)\\
 & = - \sum (e^{2i\theta_j}q_j\psilr_0^\dagger +e^{-2i\theta_j}\psilr_0 q_j^\dagger) +C_r,
\end{align*}
where $C_r = -r_0 \psilr_0^\dagger - \psilr_0 r_0^\dagger+\sum_{j}  \vect\big(\Pi_{\matlr} G_{j,\theta}\big) \vect\big(\Pi_{\matlr} G_{j,\theta}\big)^\dagger-g_{j,\theta}(\psilr_0) g_{j,\theta}^\dagger(\psilr_0)$.

\medskip
{\noindent {\bf Step 5: Proof that $q_j = 0$ for one-body operator $L_j$.}} \medskip

From above, we have
\begin{align*}
2 Q_j =& (L_j-\ell_j)\newprod \residual{\matlr_0}{G_j}-\residual{\matlr_0}{(L_j-\ell_j)\newprod \residual{\matlr_0}{G_{j}}} \\
    &\qquad\qquad -\Tr\big(\matlr_0^\dagger (L_j-\ell_j)\newprod \residual{\matlr_0}{G_j}\big)\matlr_0 -\delta U_jU^\dagger G_j P_{\bar{V}}^\perp-P_U^\perp G_j \bar{V}\delta V_j^\transpose.
\end{align*}
During proving \propref{prop:stopped_error}, it has been shown that $\residual{\matlr}{L_j\newprod \matlr} =  0$ \eqref{eq:vanish_res} if $L_j$ acts on only one-subsystem, so that it is easy to know that $\residual{\matlr}{G_j} =  0$. As a consequence, 
\begin{align*}
2 Q_j =&  -\delta U_jU^\dagger G_j P_{\bar{V}}^\perp-P_U^\perp G_j \bar{V}\delta V_j^\transpose.
\end{align*}
By \propref{thm::local_sde}, one can more explicitly express it as
\begin{align*}
2 Q_j =&  - P_{U}^\perp G_j \bar{V} S^{-1} U^\dagger G_j P_{\bar{V}}^\perp-P_U^\perp G_j \bar{V} S^{-1} U^\dagger G_j P_{\bar{V}}^\perp.
\end{align*}
In case $L_j$ acts on the left sub-system, and during proving \propref{prop:stopped_error}, we have shown that $G_j = (L_j - \ell_j) \newprod \matlr_0 = (L_j - \ell_j) U S V^\transpose$. Hence, we have $G_j P_{\bar{V}}^\perp = 0$ so that $Q_j = 0$. If $L_j$ acts on the right sub-system, we similarly have $P_{U}^\perp G_j = 0$ so that $Q_j = 0$. In summary, for one-body Lindblad operator, one always has $Q_j = \mat(q_j) = 0$, which completes the proof for the second part.

\subsection{Proof of \propref{thm:biaspha}}
\label{prf:biaspha}

We first show that $\psilr$ is perpendicular to $q_j$,
\begin{align*}
    \inner{\psilr}{q_j}  &= \inner{\matlr}{Q_j}_{\fro} \\
    &\myeq{\eqref{eqn::Cr_r0_qj}}  \frac{1}{2}\Tr\Big(\matlr ^\dagger\big( (L_j-\ell_j)\newprod \residual{\matlr}{G_j}-\residual{\matlr}{(L_j-\ell_j)\newprod \residual{\matlr}{G_{j}}} \\
    &\qquad\qquad-\Tr\big(\matlr^\dagger (L_j-\ell_j)\newprod \residual{\matlr}{G_j}\big)\matlr-\eta_j\big) \Big) \\
    &= - \frac{1}{2}\Tr\big(\matlr^\dagger(\delta U_jU^\dagger G_j P_{\bar{V}}^\perp+P_U^\perp G_j \bar{V}\delta V_j^\transpose) \big)\\
    &\myeq{\eqref{eqn:gauge}} - \frac{1}{2} \Tr\big(\bar{V} S^\dagger U^\dagger\delta U_jU^\dagger G_j P_{\bar{V}}^\perp + S^\dagger U^\dagger P_U^\perp G_j \bar{V}\delta V_j^\transpose\bar{V}\big)\\
    &=0,
\end{align*}
where the second line used the fact that $\Tr(\matlr^\dagger\residual{\matlr}{\cdot } )=0$ and $\Tr\big(\matlr^\dagger \matlr\big) = 1$;
the last line used the orthogonal constraint \eqref{eqn:gauge}.
Then we can expand $\norm{\dot{\varrho}_0 - \dot{\rho}_0}_\fro^2$ and obtain
\begin{align*}
    \norm{\dot{\varrho}_0 - \dot{\rho}_0}_\fro^2 &=\norm{ -\sum_{j=1}^d (e^{2i\theta_j}q_j\psilr_0^\dagger +e^{-2i\theta_j}\psilr_0 q_j^\dagger) +C_r}_\fro^2\\
    & = \norm{C_r}_\fro^2 + \sum_{j,k=1}^d\ \Tr\big((e^{2i\theta_j}q_j\psilr_0^\dagger+e^{-2i\theta_j}\psilr_0 q_j^\dagger) (e^{2i\theta_k}q_k\psilr_0^\dagger+e^{-2i\theta_k}\psilr_0 q_k^\dagger)\big) \\
    &\qquad -2\sum_{j=1}^d \Re \Tr\big((e^{2i\theta_j}q_j\psilr_0^\dagger +e^{-2i\theta_j}\psilr_0 q_j^\dagger)C_r\big)\\
    & = \norm{C_r}_\fro^2 + 2\sum_{j=1}^d\ \norm{q_j}_\fro^2 + \sum_{j\neq k} \Tr\big(e^{2i(\theta_j-\theta_k)}q_jq_k^\dagger + e^{-2i(\theta_j-\theta_k)}q_k q_j^\dagger \big) \\
    &\quad- 4 \sum_{j=1}^d\ \Re\Tr\big(e^{2i\theta_j}\psilr_0^\dagger C_r q_j \big) \\
    &=\norm{C_r}_\fro^2 + 2\sum_{j=1}^d\ \norm{q_j}_\fro^2-4\sum_{j=1}^d\ \Re \big(e^{2i\theta_j} \inner{\psilr_0}{C_r q_j} \big) \\
    & \qquad + 2\sum_{j \neq k} \Re\big(e^{2i(\theta_j-\theta_k)}\langle q_k,q_j\rangle \big),
\end{align*}
where in the second line, we used the Hermiticity of $C_r$; in the third line, we used the above verified orthogonality $\inner{\psilr_0}{q_j} = 0$. By taking the partial derivative with respect to the phases $\theta_j$, one has
\begin{align*}
    &\frac{\partial}{\partial \theta_j} \norm{\dot{\varrho}(0)-\dot{\rho}(0)}_\fro^2 \\
    =&\ 8\Im\big(e^{2i\theta_j} \inner{\psilr_0}{C_r q_j} \big) + 2 \sum_{k:\ k \neq j} \Re\big(2i e^{2i (\theta_j - \theta_k)} \inner{q_k}{q_j}\big)  + 2 \sum_{k:\ k\neq j} \Re\big(-2 i e^{2i(\theta_k-\theta_j)} \inner{q_j}{q_k} \big)\\
    =&\ 8\Im\big(e^{2i\theta_j} \inner{\psilr_0}{C_r q_j} \big) + 4 \sum_{k:\ k \neq j} \Re\big(2i e^{2i (\theta_j - \theta_k)} \inner{q_k}{q_j}\big)  \\
    =&\ 8\Im \Big\{e^{2i\theta_j} \Big(\inner{\psilr_0}{C_r q_j} - \sum_{k:\ k \neq j}e^{-2i\theta_k} \inner{q_k}{q_j} \Big) \Big\}.
\end{align*}
When the above gradient vanishes, one obtains \eqref{eq:statphase}. \\

\subsection{Proof of \propref{thm:phase}}
\label{prf:phase}
When $L_j$ is one-body, the projected SDE \eqref{eqn:projsde} has a simplified form in \eqref{eq::simplified_lr}, which is also listed below again for convenience:
\begin{align*}
    \dd {\matlr} =\underbrace{\big(A^I({\matlr}) + i  \residual{{\matlr} }{H\newprod {\matlr} }\big)}_{:=\ \tilde{A}(\matlr)} \dd t +\sum_j G_{j,\theta}({\matlr} )\, \dd W_j.
\end{align*}
We remark that the drift term $\tilde{A}$ is phase-independent and does not directly contribute to the phase optimization. We denote its vectorized form as $\tilde{a}= \vect(\tilde{A})$, so that the vectorized low-rank dynamics takes the following form:
\begin{align*}
\dd \psilr = \tilde{a}(\psilr)\ \dd t + \sum e^{i\theta_j}g_j(\psilr)\ \dd W_j.
\end{align*}
Let us first compute the rate of change of the observable with respect to time:
\begin{align*}
    \dd \langle O\rangle_{\psilr}&= \psilr^\dagger O \dd \psilr + \dd\psilr^\dagger O  \psilr + \dd \psilr ^\dagger O \dd \psilr \\
    &=\psilr^\dagger O \tilde{a}(\psilr) + \big(\tilde{a}(\psilr)\big)^\dagger O \psilr +\sum_j  \langle O \rangle_{g_j(\psilr)} \dd t \\
    &\qquad + \sum_j \Big(e^{-i\theta_j} \big(g_{j}(\psilr)\big)^\dagger O \psilr +e^{i\theta_j}\psilr^\dagger O g_{j}(\psilr)\Big) \dd W_j.
\end{align*}
Therefore, the rate of change of the second moment is
\begin{align*}
   &\ \frac{\dd}{\dd t} \mathbb{E} \big[\langle O \rangle_{\psilr}^2 \big] \\
   =&\ \mathbb{E} \big(2 \langle O \rangle_{\psilr} \dd\langle O\rangle_{\psilr}+ \dd\langle O\rangle_{\psilr} \dd\langle O\rangle_{\psilr} \big) \\
   =&\ \mathbb{E} \Big(2\langle O\rangle_{\psilr}\big( \psilr^\dagger O \tilde{a}(\psilr) + \tilde{a}(\psilr)^{\dagger} O \psilr +\sum_j  \langle O \rangle_{g_j(\psilr)}\big) + \sum_j \big(e^{-i\theta_j}g_{j}(\psilr)^\dagger O \psilr +e^{i\theta_j}\psilr^\dagger O g_{j}(\psilr)\big)^2 \Big) \\
   =&\ C_0 +4\sum_j  \mathbb{E} \big(\Re(e^{i\theta_j} Z_j(\psilr))\big)^2,
\end{align*}
where  $Z_j(\psilr) := \inner{\psilr}{Og_j(\psilr)} = \langle O \newprod \matlr,G_j(\matlr)\rangle_{\fro}$, and the constant $C_0$ is independent of the phase and it takes the form
\begin{align*}
C_0 =  \mathbb{E} \Big(2\langle O\rangle_{\psilr}\big( \psilr^\dagger O \tilde{a}(\psilr) + \tilde{a}(\psilr)^{\dagger} O \psilr+\sum_{j} \langle O \rangle_{g_j(\psilr)} \big)\Big).
\end{align*}
This proves \eqref{eqn:ratej} and the remaining conclusions in \propref{thm:phase} can be easily validated.

\end{document}